\documentclass[12pt]{article}
\usepackage{a4wide}

\newcounter{SCitem}

\newcounter{Coneitem}

\newcounter{Ctwoitem}

\newcounter{Koneitem}

\newcounter{Ktwoitem}

\usepackage{amsmath,amsthm}
\usepackage{amsfonts}
\usepackage{amscd}
\usepackage{amssymb}
\usepackage{mathtools}
\usepackage{comment}

\usepackage{mathabx}
\let\mathscr\undefined
\usepackage{mathrsfs}

\renewcommand{\le}{\leqslant}

\renewcommand{\ge}{\geqslant}

\usepackage{graphicx}
\usepackage{dsfont}
\usepackage{color}
\usepackage{bbm}

\usepackage{tikz-cd}
\usepackage[abs]{overpic} 
\usepackage{bm}

\newcommand*{\longhookrightarrow}{\ensuremath{\lhook\joinrel\relbar\joinrel\rightarrow}}

\newtheorem{TheoremA}{Theorem}

\newtheorem{PropositionA}[TheoremA]{Proposition}

\newtheorem{theorem}{Theorem}[section]
\newtheorem{lemma}[theorem]{Lemma}

\newtheorem{proposition}[theorem]{Proposition}

\newtheorem*{question*}{Question}

\theoremstyle{definition}
\newtheorem*{definition*}{Definition}

\newtheorem*{example*}{Example}
\newtheorem{example}[theorem]{Example}
\newtheorem*{observation*}{Observation}

\newtheorem*{Goal*}{Goal}

\newtheorem*{Assumption*}{Assumption}

\theoremstyle{remark}
\newtheorem*{remark*}{Remark}
\newtheorem{remark}[theorem]{Remark}

\numberwithin{equation}{section}

\newcommand{\ow}{\omega}
\newcommand{\p}{\partial}

\newcommand{\J}{\mathcal{J}}
\newcommand{\C}{{\mathbb{C}}}
\newcommand{\R}{{\mathbb{R}}}
\newcommand{\Q}{{\mathbb{Q}}}
\newcommand{\Z}{{\mathbb{Z}}}

\newcommand{\D}{{\mathbb{D}}}

\newcommand{\CP}{\C P}

\DeclareMathOperator{\tr}{tr}
\DeclareMathOperator{\image}{im}

\DeclareMathOperator{\PSL}{PSL}

\DeclareMathOperator{\GL}{GL}
\DeclareMathOperator{\id}{\mathds{1}}

\DeclareMathOperator{\Ham}{Ham}

\DeclareMathOperator{\Fix}{Fix}
\DeclareMathOperator{\pt}{pt}
\DeclareMathOperator{\PD}{PD}

\DeclareMathOperator{\st}{st}

\DeclareMathOperator{\FS}{FS}
\DeclareMathOperator{\ev}{ev}

\newcommand{\joe}[1]{\textcolor{teal}{#1}}
\newcommand{\joontae}[1]{\textcolor{purple}{#1}}

\usepackage[colorlinks]{hyperref}
\hypersetup{ 
     colorlinks=blue, 
     linkcolor=blue, 
     citecolor=blue,       
     }

\begin{document}

\title
{
Homological actions of anti-symplectic involutions on toric del Pezzo surfaces
}

\author{Jo\'{e} Brendel, Joontae Kim, and Jiyeon Moon}

\maketitle

\begin{center}
  \textit{Dedicated to Kai Cieliebak on his 60th birthday}
\end{center}
\vspace{0.2cm}

\begin{abstract}
We study anti-symplectic involutions on toric del Pezzo surfaces. Our main result is a full classification of their possible actions on homology and of the diffeomorphism type of their fixed point set, completing the study started by the authors in \cite{BrKiMo23}. Our results show that these classifications agree with the corresponding classifications in (real) algebraic geometry. As a byproduct, we find that all real Lagrangians in toric del Pezzo surfaces are connected. The main ingredients of the proof are constraints derived from $J$-holomorphic curve theory and an adaptation of the Kalinin spectral sequence to the symplectic setting.
\end{abstract}

\tableofcontents

\section{Introduction}\label{sec: intro}

A smooth involution $R \colon X \rightarrow X$ on a symplectic manifold $(X,\omega)$ is called \emph{anti-symplectic} if it satisfies $R^*\omega = -\omega$. Its fixed point locus $\Fix(R)$ is either empty or a Lagrangian submanifold. A Lagrangian $L \subset X$ is called \emph{real} if it can be obtained as such a fixed point set. Real Lagrangians are the object of study of the celebrated \emph{Arnol'd--Givental conjecture} \cite[Theorem~C]{Giv89}. A proof, in full generality, was recently announced by Bai--Shelukhin--Wang--Xu \cite{BSWX26} and independently by Hirschi--Porcelli \cite{HirPor26}.
We also refer to \cite{Fra04} and references therein.

This paper is motivated by the symplectic classification question of anti-symplectic involutions. We say that two anti-symplectic involutions $R_0,R_1$ are \emph{Hamiltonian isotopic} if there is $\phi \in \Ham(X,\omega)$ such that $R_1 = \phi^{-1} R_0  \phi$. 

\begin{question*}
    Classify anti-symplectic involutions on $X$ up to Hamiltonian isotopy. 
\end{question*}

There are variations of this question: One can ask it for symplectomorphisms instead of Hamiltonian diffeomorphisms, or ask for similar classifications of the real Lagrangians obtained as fixed point sets. This latter question is strictly weaker, since real Lagrangians are Hamiltonian isotopic if their anti-symplectic involutions are. In \cite{KiMo21}, it was shown that any two anti-symplectic involutions on monotone $Q=S^2 \times S^2$ which fix a Lagrangian sphere are Hamiltonian isotopic. Besides this result, very little is known.
Building on the work of Cieliebak--Schwingenheuer \cite{CiSc19}, it was proved in \cite{Ki20} that every real Lagrangian torus in monotone $Q$ is Hamiltonian isotopic to the Clifford torus. Another result related to the question is due to Kharlamov--Shevchishin~\cite{KS21} where a weaker equivalence relation is studied; they classify anti-symplectic involutions on rational symplectic four-manifolds up to equivariant deformation equivalence.

The above question is inspired and motivated by (real) algebraic geometry. Anti-symplectic involutions can be viewed as the symplectic analogue of \emph{real structures}, i.e.\ anti-holomorphic involutions. Their fixed point sets are \emph{real loci}. From this vantage point, the question becomes especially salient: Assume for example that $X$ is a projective variety, meaning, in particular, that it is both complex algebraic as well as symplectic (with the induced Fubini--Study form). Then it is natural to ask whether every anti-symplectic involution is Hamiltonian isotopic to a real structure. The latter are well-understood in many interesting cases, see for example \cite{DeItKh00, Ma20, Si89}. It is a general theme in symplectic geometry to ask how much more flexibility exists in the symplectic case when compared to the algebraic one, and this is a natural instance thereof. 
In this paper, we take a first step towards the above classification question for \emph{toric del Pezzo surfaces}, meaning monotone $Q = S^2 \times S^2$ and monotone $k$-fold blow ups $\D_k$ of $\CP^2$ for $k \in \{0,1,2,3\}$. We classify how anti-symplectic involutions act on homology and which diffeomorphism type their fixed point set has. For $Q$, we fix the standard basis $H_2(Q) = \langle \alpha, \beta \rangle$ formed by the two sphere factors; for $\D_k$ we fix a basis $H_2(\D_k) = \langle H, E_1, \ldots, E_k \rangle$ formed by the line class $H$ and the classes $E_i$ of the $k$ exceptional spheres. 

\begin{TheoremA}\label{thm: mainA}
Let $(X,\ow)$ be a toric symplectic del Pezzo surface and $R$ an anti-symplectic involution on $X$. Then the diffeomorphism type of $\Fix(R)$ and the homological action $R_*$ on $H_2(X)$, are among those listed in Table~\ref{tab: main_result}. All the cases we list are realized and furthermore there is a correspondence between diffeomorphism types of $\Fix (R)$ and homological actions in the following sense: In any line of the table, $\Fix(R)$ is diffeomorphic to one of the entries of the second column if and only if $R_*$ is given by one of the matrices in the third column.
\begin{table}[!hbt]
\centering
 {\small
\begin{tabular}{|c||c|l|}
  \hline
  $X$ & $\Fix(R)$ &
  Homological Actions $R_*$ on $H_2(X)$ by Anti-Symplectic Involutions\\
  \hline\rule{0pt}{3ex}

  $Q$ & $S^2$ &
  $\begin{pmatrix}
    0 & -1 \\
    -1 & 0
  \end{pmatrix}$\\
  \cline{2-3}\rule{0pt}{3ex}

  & $T^2$, $\varnothing$ &
  $\begin{pmatrix}
    -1 & 0 \\
    0 & -1
  \end{pmatrix}$\\
  \hline\rule{0pt}{2.5ex}

  $\D_0$ & $\R P^2$ &
  $\begin{pmatrix}
    -1
  \end{pmatrix}$\\
  \hline\rule{0pt}{3ex}

  $\D_1$ & $\#_2\R P^2$ &
  $\begin{pmatrix}
    -1 & 0 \\
    0 & -1
  \end{pmatrix}$\\
  \hline\rule{0pt}{3ex}

  $\D_2$ & $\R P^2$ &
  $\begin{pmatrix}
    -1 & 0 & 0 \\
    0 & 0 & -1 \\
    0 & -1 & 0
  \end{pmatrix}$\\
  \cline{2-3}\rule{0pt}{3ex}

  & $\#_3\R P^2$ &
  $\begin{pmatrix}
    -1 & 0 & 0 \\
    0 & -1 & 0 \\
    0 & 0 & -1
  \end{pmatrix}$\\
  \hline\rule{0pt}{3ex}

  $\D_3$ & $S^2$ &
  $\begin{pmatrix}
    -2 & -1 & -1 & -1\\
    1 & 0 & 1 & 1\\
    1 & 1 & 1 & 0\\
    1 & 1 & 0 & 1
  \end{pmatrix}$
  $\begin{pmatrix}
    -2 & -1 & -1 & -1\\
    1 & 1 & 1 & 0\\
    1 & 1 & 0 & 1\\
    1 & 0 & 1 & 1
  \end{pmatrix}$
  $\begin{pmatrix}
    -2 & -1 & -1 & -1\\
    1 & 1 & 0 & 1\\
    1 & 0 & 1 & 1\\
    1 & 1 & 1 & 0
  \end{pmatrix}$\\
  \cline{2-3}\rule{0pt}{3ex}

  & $T^2$, $\varnothing$ &
  $\begin{pmatrix}
    -2 & -1 & -1 & -1\\
    1 & 0 & 1 & 1\\
    1 & 1 & 0 & 1\\
    1 & 1 & 1 & 0
  \end{pmatrix}$\\
  \cline{2-3}\rule{0pt}{3ex}

  & $\#_2\R P^2$ &
  $\begin{pmatrix}
    -1 & 0 & 0 & 0\\
    0 & 0 & -1 & 0\\
    0 & -1 & 0 & 0\\
    0 & 0 & 0 & -1
  \end{pmatrix}$
  $\begin{pmatrix}
    -1 & 0 & 0 & 0\\
    0 & 0 & 0 & -1\\
    0 & 0 & -1 & 0\\
    0 & -1 & 0 & 0
  \end{pmatrix}$
  $\begin{pmatrix}
    -1 & 0 & 0 & 0\\
    0 & -1 & 0 & 0\\
    0 & 0 & 0 & -1\\
    0 & 0 & -1 & 0
  \end{pmatrix}$\\
  \cline{2-3}\rule{0pt}{3ex}

  & $\#_4\R P^2$ &
  $\begin{pmatrix}
    -1 & 0 & 0 & 0\\
    0 & -1 & 0 & 0\\
    0 & 0 & -1 & 0\\
    0 & 0 & 0 & -1
  \end{pmatrix}$\\
  \hline
\end{tabular}}
  \caption{Summary of the main result: Possible homological actions and diffeomorphism types of the fixed point sets.}
  \label{tab: main_result}
\end{table}
\end{TheoremA}
Since $H_1(X) = H_3(X) = 0$ and one can easily show that anti-symplectic involutions act by the identity on $H_0(X)$ and $H_4(X)$, our result gives a complete description of the possible actions on homology. Let us also point out that our topological classification of the fixed point sets agrees with the classification in (real) algebraic geometry - see the survey by Koll\'{a}r \cite[Corollary~5.4]{Ko97} - a given diffeomorphism type can be realized in $X$ as real Lagrangian if and only if it can be realized as real locus of an anti-holomorphic involution. This provides some evidence for the guess that every anti-symplectic involution should be Hamiltonian isotopic to an anti-holomorphic one. \medskip

The paper and the proof are structured as follows. The constraints on the homological actions come from smooth topology and from $J$-holomorphic curve theory. In del Pezzo surfaces, $J$-holomorphic spheres are well understood by the work of McDuff \cite{Mc90} and Evans \cite{Ev10}. We discuss this in Section~\ref{sec: constraints}, and apply it to the cases at hand in Section~\ref{sec: computations}. In real algebraic geometry, Kalinin's spectral sequence relates the homological action of an anti-holomorphic involution to the topology of the ambient space and that of the fixed point set, see \cite[Section~2.1]{Kh06} and \cite[Corollary~3.6.12]{Ma20}. We adapt it to the symplectic context to obtain the following:

\begin{PropositionA}
    \label{thm: b0b1formula}
    Let $(X,\ow)$ be a connected closed symplectic four-manifold with $H_1(X;\Z_2)=0$. If $R\colon X\to X$ is an anti-symplectic involution with $L=\Fix(R)\ne \varnothing$, then
    \begin{equation}\label{eq: b0b1formula}
        \begin{aligned}
            b_0(L) &=\frac{1}{2}\left(\sum_{i=0}^4b_i(X) - b_2^{-1}(R) - a
	(R) \right), \\
	    b_1(L) &= b_2^{-1}(R) - a(R),
        \end{aligned}	
    \end{equation}
    where $b_i(-)$ is the $i$-th Betti numbers over $\Z_2$ coefficients, $b_2^{-1}(R)$ is the dimension of the $(-1)$-eigenspace of $R_*^{\Q}\colon H_2(X;\Q)\to H_2(X;\Q)$, and $a(R)$ is the rank of the map $\id+R^{\Z_2}_*\colon H_2(X;\Z_2)\to H_2(X;\Z_2)$.
\end{PropositionA}

This has an important consequence: Together with the constraints on the homological actions, it allows us, in Section \ref{sec: connectedness}, to show that every real Lagrangian in a toric del Pezzo surface is connected. This completes the classification of diffeomorphism types of real Lagrangians in toric del Pezzo surfaces, which the authors started in \cite{BrKiMo23}, by removing the connectedness assumption in \cite[Theorem D]{BrKiMo23}. In Section \ref{sec: diffeotypes}, we match the diffeomorphism types of $\Fix(R)$ with the homological action $R_*$ in case $\Fix(R)$ is not empty. In Section \ref{sec: emptyfix}, we treat the case of empty fixed point sets. In Section \ref{sec: existence}, we construct anti-symplectic involutions realizing all entries listed in Table~\ref{tab: main_result}. All cases - except for the fixed point-free one - follow from the results in \cite{BrKiMo23}, where involutions on toric moment polytopes were lifted to anti-symplectic involutions on the corresponding symplectic toric manifold. In this paper we compute their actions on homology. To realize the fixed point-free anti-symplectic involutions, we prove something more general.

\begin{PropositionA}\label{prop: empty}
    Let $(X^{2n},\omega)$ be a toric symplectic manifold whose moment polytope $\Delta \subset \R^n$ satisfies $\Delta = -\Delta$. Then $X$ admits a fixed point free anti-symplectic involution.  
\end{PropositionA}

Note that the moment polytopes of $Q$ and $\D_3$ are precisely those satisfying $\Delta = -\Delta$ in the above list. Section~\ref{sec: D4D5} is an addendum in which we discuss obstructions to homological actions for $\D_4$ and show that every real Lagrangian in $\D_4$ is connected, see Proposition~\ref{prop: d4_connectedness}. Furthermore, we show that $\D_5$ admits a \emph{disconnected} real Lagrangian which is diffeomorphic to $S^2 \sqcup S^2$. The cases $\D_k$ for $k \in \{4,\ldots,8\}$ are not toric, meaning that we do not have the same tools from \cite{BrKiMo23} at our disposal as for \emph{toric} del Pezzo surfaces which help us construct anti-symplectic involutions. 

\subsection*{Acknowledgements} JB is supported by SNSF
Ambizione Grant PZ00P2-223460. JK and JM are supported by the National Research Foundation of Korea (NRF) grants funded by the Korean government through the G-LAMP program (MOE, RS-2024-00441954), with JK additionally supported by the NRF (MIST, RS-2026-25598947).

\subsection*{Statement on the use of LLMs}
We wrote a version of this paper which we considered to be ready for submission completely without the help of LLMs - except to generate the figures. On November 30th we asked ChatGPT~6.2 Astra to write a full referee report for this version. It found a mathematical error in our treatment of $J$-holomorphic curves in Section~\ref{sec: constraints} and cases we had mistakenly omitted in the statement of Proposition~\ref{prop: d4_connectedness}. We fixed these issues such as many other typos and smaller mistakes it detected. None of these changes altered the main results, the approach, or the structure of the paper. The authors take full responsibility for the contents of this paper.

\section{Constraints on homological actions} \label{sec: constraints}

Let $R \colon X \to X$ be an anti-symplectic involution on a del Pezzo surface. 
Before moving to constraints coming from $J$-holomorphic curve theory, we start by considering topological constraints on the action $R_*$ on homology.
\begin{enumerate}
\item[(C1)]\refstepcounter{Coneitem}\label{eq: C1} Since $R$ is orientation-preserving, it preserves the intersection pairing on $H_2(X)$, that is, $R_*A\bullet R_*B = A\bullet B$ holds for all $A,B\in H_2(X)$.
	\item[(C2)]\refstepcounter{Ctwoitem}\label{eq: C2} Since $R$ is an involution, so is $R_*$, that is, $R_*^2=\id$ on $H_2(X)$.
\end{enumerate}
The topology of the (possibly empty) fixed locus $L=\Fix(R)$ is constrained by the following:
\begin{itemize}
	\item By Smith theory, we have
$$
\dim H_*(X;\Z_2) \ge \dim H_*(L;\Z_2)\quad \text{and} \quad
	\chi(X) = \chi(L) \mod 2.
$$
	\item The Lefschetz trace theorem gives
\begin{align*}
\chi(L) &= \sum_{i=0}^4 (-1)^i\tr\big(R_*^\Q\colon H_i(X;\Q)\to H_i(X;\Q)\big) \\
&= 2+\tr\big(R_*^\Q\colon H_2(X;\Q)\to H_2(X;\Q)\big).
\end{align*}
    \end{itemize}
We refer to \cite{CoFl64,DeItKh00} for relevant background of the topology of involutions. \medskip

A key ingredient to classify the homological actions of anti-symplectic involutions on a (not necessarily toric) del Pezzo surface arises from the genus~zero Gromov--Witten theory of $J$-holomorphic curves.
We mainly use the results of \cite[Section~4]{Ev10}, and we refer to the excellent accounts \cite{Mc90, McSa12} for the relevant notions and details.

Suppose that $X=\D_k$ for $1\le k \le 4$, and for $i\ne j$, write the class
$$
S_{ij}=H-E_i-E_j \in H_2(X).
$$
\begin{remark}
By convention, when we refer to classes such as $E_i$, $S_{ij}$, $H-E_i$, $2H-\sum_{j=1}^3E_{i_j}$, and $2H - \sum_{i=1}^4 E_{i}$, 
we mean that $k$ is large enough for them to be defined.
Otherwise, the corresponding classes should be disregarded.
\end{remark}
Let $\J$ denote the space of compatible almost complex structures on $X$.
A smooth map $u\colon S^2\to X$ is called \emph{$J$-holomorphic} if $\overline{\p}_J(u)=\frac{1}{2}(du+J\circ du\circ j)=0$, where $j$ is the standard complex structure on $S^2\cong \C P^1$.
The non-negative quantity $E(u)=\int_{S^2} u^*\ow$ of a $J$-holomorphic sphere $u\colon S^2\to X$ is called the \emph{area} (or \emph{energy}) of $u$.
By monotonicity and our normalisation of the standard symplectic form $\ow_{\D_k}$ on $\D_k$, the smallest possible positive area of a $J$-holomorphic sphere is 1.
We call $A\in H_2(X)$ an \emph{area 1 class} if there is $J\in \J$ such that $A$ is represented by a $J$-holomorphic sphere of unit area.
An \emph{area 2 class} is defined similarly, using simple $J$-holomorphic spheres of area 2.

Our first step is to understand area 1 classes.
\begin{lemma}[{\cite[Corollary~4.7 and Lemmas~4.5 and~4.9]{Ev10}}]\label{lem: area1class}
Let $J\in \J$ be given. Then the following holds:
\begin{itemize}
	\item Every $J$-holomorphic sphere $u\colon S^2\to X$ with area 1 represents either the class $E_i$ or the class $S_{ij}$.
    Moreover, $u$ is simple and embedded.
	\item Conversely, if $A\in H_2(X)$ is either the class $E_i$ or the class $S_{ij}$, there is a unique $J$-holomorphic sphere in $X$ with area $1$ in the class $A$.
\end{itemize}
\end{lemma}
\begin{proof}
Let $J\in \J$ be given.
First of all, since the unit area is the minimal positive area of a $J$-holomorphic sphere, $u$ is simple.
For brevity, we write $\sum_i$ for $\sum_{i=1}^k$.
\medskip

\noindent For the first point, let $A=aH+\sum b_iE_i$ be the class of $u$, that is, $[u]:=u_*[S^2]=A$.
Since $c_1(\D_k)=\PD(3H-\sum_i E_i)=[\ow_{\D_k}]$, we have $A\bullet A=a^2-\sum_i b_i^2$ and
\begin{equation}\label{eq: a1_c1A}
1=c_1(A)=3a+\sum_i b_i,
\end{equation}
and it follows from adjunction inequality that
\begin{equation}\label{eq: a1_adjunction}
0 \le A\bullet A - c_1(A) + \chi(S^2) = a^2-\sum_i b_i^2 +1 
\quad\iff\quad \sum_i b_i^2 \le a^2+1.
\end{equation}
Applying the Cauchy--Schwarz inequality in \eqref{eq: a1_c1A} yields that $(1-3a)^2\le k\sum_i b_i^2$. 
Using \eqref{eq: a1_adjunction}, we obtain
\begin{equation}\label{eq: a1_k_lower}
    k\ge \frac{(1-3a)^2}{a^2+1}.
\end{equation}
A direct analysis shows that $|a|\ge 2$ would imply $k\ge 5$, contradicting the assumption on~$k$.\medskip

\noindent{\bf Case 1: $a=0$.}
From \eqref{eq: a1_adjunction}, we have $\sum_i b_i^2\le 1$, implying that there is $1\le j\le k$ such that $b_j=\pm 1$ and $b_i=0$ for $i\ne j$.
By \eqref{eq: a1_c1A}, we thus obtain $b_j=1$, that is, $A=E_j$.\medskip

\noindent{\bf Case 2: $a=1$.} From \eqref{eq: a1_k_lower}, get $k\ge 2$.
In a similar fashion, we have $\sum_i b_i^2\le 2$ and $\sum_i b_i=-2$. 
Hence, the only nonzero coefficients are $b_{i_1}=b_{i_2}=-1$ for some distinct indices $i_1$ and $i_2$.
Consequently, $A=H-E_{i_1}-E_{i_2}=S_{i_1,i_2}$.\medskip

\noindent{\bf Case 3: $a=-1$.} Here, $\sum_i b_i^2\le 2$, while $\sum_i b_i = 4$, which is impossible for integers $b_i$.
Hence, this case does not occur.\medskip

Now the adjunction inequality shows that every $J$-holomorphic sphere in the class $A$ is embedded.\medskip

\noindent To prove the second point, let $A\in H_2(X)$ be either the class $E_i$ or the class $S_{ij}$.
Let $J_0,J_1\in \J$ be given.
By analysing genus zero stable curves with one marked point and area~1 \cite[Lemma~4.8]{Ev10}, we find that the evaluation maps
$$
\ev_i\colon\mathcal{M}_{0,1}^*(A;J_i)\to X,\qquad [u,z]\mapsto u(z),\qquad i=0,1,
$$
are bordant pseudocycles, where $\mathcal{M}_{0,1}^*(A;J_i)=\mathcal{M}^*(A;J_i)\times_{\PSL(2,\C)}S^2$ is the moduli space of simple 1-pointed $J_i$-holomorphic spheres in the class $A$.
Let $J_{\st}$ denote the standard complex structure on $X$.
Then the evaluation map $\ev_{J_{\st}}\colon \mathcal{M}^*_{0,1}(A,J_{\st})\cong S^2\to X$ defines a cycle in $X$ representing the class $A$.
The intersection number satisfies $\ev_{J_{\st}}\bullet A = A\bullet A\ne 0$, and hence $\ev_J\bullet A \ne 0$ by \cite[Lemma~3.12]{Ev10} or \cite[Lemma~6.5.6]{McSa12}.
This implies that $\mathcal{M}^*_{0,1}(A;J)$ is not empty, establishing the existence part.
Uniqueness follows from the positivity of intersections, since $A\bullet A=-1$.
\end{proof}
We examine area 2 classes next. 
In this case, we additionally require that $J$-holomorphic spheres with area 2 are simple, since some area 2 classes can be represented by multiply covered curves.
\begin{lemma}\label{lem: area2class}
Let $J\in \J$ be given.
Then the following holds:
\begin{itemize}
	\item Every simple $J$-holomorphic sphere $u\colon S^2\to X$ with area 2 represents either the class $H-E_i$ or the class $2H-\sum_{i=1}^4 E_i$.
    Moreover, $u$ is embedded.
	\item Conversely, if $A\in H_2(X)$ is either the class $H-E_i$ or the class $2H-\sum_{i=1}^4 E_i$, there exists a $J$-holomorphic sphere with area 2 in the class $A$.
\end{itemize}
\end{lemma}
\begin{proof}
The strategy is similar to that in Lemma~\ref{lem: area1class}.
Let $J\in \J$ be given.
For the first point, let $A=aH+\sum_i b_iE_i\in H_2(X)$ denote the class of a simple $J$-holomorphic sphere with area 2.
Then we have
\begin{equation*}
    2 = 3a + \sum_i b_i \qquad \text{and} \qquad 
    \sum_i b_i^2 \le a^2,
\end{equation*}
and these relations rule out $a=0$.
Hence, we obtain
$$
k\ge \frac{(2-3a)^2}{a^2}.
$$
In this case, $|a|\ge 3$ would imply $k\ge 6$, so it suffices to consider $|a|\le 2$.
Repeating the case analysis from the proof of Lemma~\ref{lem: area1class}, we find that the class $A$ is either $H-E_i$ or $2H-\sum_{i=1}^4E_i$.
The adjunction inequality then implies that every simple $J$-holomorphic sphere in either class is embedded.
\medskip

\noindent For the second point, let $A\in H_2(X)$ be either the class $H-E_i$ or the class $2H-\sum_{i=1}^4E_i$.
In the case $A=H-E_i$, it is shown in \cite[Section~4.2]{Ev10} that the bordism class of the evaluation map
$$
\ev_J\colon \mathcal{M}^*_{0,1}(A;J)\longrightarrow X
$$
is independent of the choice of $J$.
The same result also holds almost verbatim for the class $A=2H-\sum_{i=1}^4E_i$.
For this, let $k=4$, and we point out that the area 2 class $F:=2H-\sum_{i=1}^4E_i$ may split into two area 1 classes of the form $S_{ab}+S_{cd}$, where $\{a,b,c,d\}=\{1,2,3,4\}$.
For a stable curve in $\overline{\mathcal{{M}}}^*_{0,1}(F,J)$, the only additional difference arises when the curve is nodal with two smooth components, one marked, each of area 1.
Since $S_{ab}\bullet S_{cd}=1$ for disjoint index pairs, the proof is the same as in the earlier case $H-E_i$.
This shows the GW-regularity for any $J\in \J$, and hence the bordism class of $\ev_J$ is independent of~$J$.
As in the proof of \cite[Corollary~4.13]{Ev10}, choose a point $x$ in a dense set of $X$ that is strongly transverse to the pseudocycle $\ev_{J}$.
Since $\ev_{J_{\st}}$ has intersection number 1 with $x$, the bordism invariance then gives that same intersection number for $\ev_J$, which is nonzero.
Consequently, each class $A$ under consideration is represented by a simple $J$-holomorphic sphere with area 2, as sought.
\end{proof}
For an anti-symplectic involution $R$ of $X$, we say that $J\in \J$ is \emph{$R$-anti-invariant} if $R^*J=-J$.
We abbreviate by $\J_R$ the space of compatible almost complex structures on $X$ which are $R$-anti-invariant.
By \cite[Proposition~1.1]{We05}, it is not empty and is contractible.
We write $\rho$ for an anti-holomorphic involution of $S^2\cong \C P^1$ with $\Fix(\rho)=\R P^1$.
Let $J\in \J_R$ be given.
For a $J$-holomorphic sphere $u\colon S^2\to X$, we define
$$
\mathcal{R}(u):=R\circ u\circ \rho\colon S^2\longrightarrow X.
$$
A direct computation shows that
\begin{align*}
\overline{\p}_J(\mathcal{R}(u)) &= dR\circ \overline{\p}_J(u)\circ d\rho=0, \\
[\mathcal{R}(u)] &= (\mathcal{R}(u))_*[\C P^1]=(R\circ u\circ \rho)_*[\C P^1]=R_*u_*(-[\C P^1])=R_*(-[u]), \\
E(\mathcal{R}(u)) &= \langle [\ow], R_*(-[u])\rangle = \langle -R^*[\ow],[u] \rangle = \langle [\ow], [u] \rangle = E(u).
\end{align*}
Hence, $\mathcal{R}$ defines an involution on the space of $J$-holomorphic spheres that preserves the area.
Note that if $u$ is simple, then so is $\mathcal{R}(u)$.

We now establish symplectic constraints for the homological action $R_*$ as follows:
\begin{proposition}\label{prop: symp_const}
Let $R$ be an anti-symplectic involution of a del Pezzo surface $\D_k$ for $1\le k \le 4$.
Then the following holds:
\begin{itemize}
	\item If $A\in\{E_i,\, S_{ij}\}$, then $R_*(-A)\in\{E_i,\, S_{ij}\}$.
	\item $R_*(-H)\in \{H,\, 2H-\sum_{j=1}^3E_{i_j}\}$.
\end{itemize}
\end{proposition}
\begin{proof}
Pick $J\in \J_R$.
First, it follows from Lemma~\ref{lem: area1class} that there exists a unique $J$-holomorphic sphere $u\colon S^2\to X$ of area 1 that represents the class $A$.
Since $\mathcal{R}(u)$ is a $J$-holomorphic sphere of area 1, by Lemma~\ref{lem: area1class} we have $[\mathcal{R}(u)]=R_*(-A)\in \{E_i,\, S_{ij}\}$ as claimed.\medskip

\noindent To prove the second point, by Lemma~\ref{lem: area2class}, we can choose a simple $J$-holomorphic sphere $u\colon S^2\to X$ with area 2 in the class $H-E_1$.
Then $\mathcal{R}(u)$ is again a simple $J$-holomorphic sphere with area 2, and it follows from Lemma~\ref{lem: area2class} that
$$\textstyle
R_*(-H+E_1)\in \left\{H-E_i,\, 2H-\sum_{i=1}^4 E_i\right\}.
$$
We now analyse
$$\textstyle
R_*(-H) = R_*(-E_1) + R_*(-H + E_1)\in \{E_i,\, S_{ij}\} + \left\{H,\,  2H - \sum_{i=1}^4E_{i}
       \right\}.
$$
This gives four possible cases, and by \eqref{eq: C1}, we must have $1=R_*(-H)\bullet R_*(-H)$.
A direct calculation then proves the proposition.
\end{proof}
By Proposition~\ref{prop: symp_const}, the possible images of the basis classes by the homological action of an anti-symplectic involution $R$ of a toric del Pezzo surface $X$ are given by
\begin{itemize}
    \item [(SC)]\refstepcounter{SCitem}\label{eq: SC} $\qquad\quad R_*H\in \left\{-H,\, -2H+\sum_{j=1}^3E_{i_j}\right\}\quad \text{and}\quad R_*E_\ell \in \{-E_i,\, -S_{ij}\}$.
\end{itemize}

\section{Computations of the obstructions in Theorem~\ref{thm: mainA}} \label{sec: computations}
In this section, we prove the obstruction part of Theorem~\ref{thm: mainA}.
More precisely, we prove the following:
\begin{proposition}
    \label{thm: R_obstr}
    If $R$ is an anti-symplectic involution on a toric del Pezzo surface $X$, then its homological action is one of the matrices in Table~\ref{tab: main_result}.
\end{proposition}
\begin{proof}
The constraints \eqref{eq: C1}, \eqref{eq: C2}, and \eqref{eq: SC} enable us to determine all possible homological actions.\medskip

\noindent\textbf{Case 1: $\D_0$, $\D_1$, and $\D_2$.}
We restrict our attention to the case $\D_2$, as the other cases follow by simpler arguments.
By \eqref{eq: SC}, we have $R_*H=-H$ and $R_*E_1\in\{-E_1,\, -E_2\}$.
If $R_*E_1=-E_1$, then $R_*E_2=-E_2$.
If $R_*E_1=-E_2$, then \eqref{eq: C2} implies that $R_*E_2=-E_1$.
Thus, Proposition~\ref{thm: R_obstr} follows for $\D_2$. \medskip

\noindent\textbf{Case 2: $Q = S^2 \times S^2$.}
This case was already treated in \cite[Lemma~2.2]{Ki20}, but we include the argument for completeness. 
In this case, \eqref{eq: SC} is not applicable.
Write $R_*=\begin{pmatrix}
	a & b \\
	c & d
\end{pmatrix}$.
By \eqref{eq: C1}, we have 
$$
	2ac = R_*\alpha \bullet R_*\alpha = 0 \qquad \text{and}\qquad 
	2bd = R_*\beta \bullet R_*\beta = 0.
$$
The anti-symplectic condition $R_*(\alpha+\beta)=-(\alpha+\beta)$ gives $a+b=-1=c+d$.
Therefore,
$$
R_*=
\begin{pmatrix}
-1 & 0 \\
0 & -1 	
\end{pmatrix}\quad \text{or}\quad
\begin{pmatrix}
	0 & -1 \\
	-1 & 0 
\end{pmatrix}.
$$
\textbf{Case 3: $\D_3$.}\label{sec: d3_action}
Using \eqref{eq: SC}, we analyse the cases by considering the possible images of $H$ and $E_i$ under $R_*$.
We first begin with considering $R_*H\in \{-H,\, -2H+E_1+E_2+E_3\}$.\medskip

\noindent\textbf{\textsf{Case (i).}} \emph{$R_*H=-H$, that is, $$R_*=\begin{pmatrix}
	-1 & a_1 & a_2 & a_3 \\
	0 & b_1 & b_2 & b_3 \\
	0 & c_1 & c_2 & c_3 \\
	0 & d_1 & d_2 & d_3
\end{pmatrix}.$$}

By \eqref{eq: C1}, for $1\le i\le 3$, we have
\begin{align*}
    0 &= H\bullet E_i = R_*H\bullet R_*E_i = -a_i.
\end{align*}
This implies that $R_*E_i\in \{-E_1,\, -E_2,\, -E_3\}$.\medskip

\noindent{\sf Subcase (i).} \emph{$R_*E_1=-E_1$.}
There are two possibilities:
$$
(R_*E_2,R_*E_3) = (-E_2, -E_3) \quad\text{or}\quad (R_*E_2,R_*E_3) = (-E_3, -E_2).
$$
These correspond, respectively, to
$$
R_*= \begin{pmatrix}
	-1 & 0 & 0 & 0 \\
	0 & -1 & 0 & 0 \\
	0 & 0 & -1 & 0 \\
	0 & 0 & 0 & -1
\end{pmatrix}\quad \text{or}\quad  
\begin{pmatrix}
	-1 & 0 & 0 & 0 \\
	0 & -1 & 0 & 0 \\
	0 & 0 & 0 & -1 \\
	0 & 0 & -1 & 0
\end{pmatrix}.
$$
\textsf{Subcase (ii).} \emph{$R_*E_1=-E_2$.}
By \eqref{eq: C2}, we have $R_*E_2=-E_1$.
Consequently, we must have $R_*E_3=-E_3$ and therefore
$$
R_*=
\begin{pmatrix}
	-1 & 0 & 0 & 0 \\
	0 & 0 & -1 & 0 \\
	0 & -1 & 0 & 0 \\
	0 & 0 & 0 & -1
\end{pmatrix}.
$$
\textsf{Subcase (iii).} \emph{$R_*E_1=-E_3$.}
By \eqref{eq: C2}, we have $R_*E_3=-E_1$, and hence $R_*E_2=-E_2$.
Therefore,
$$
R_*=\begin{pmatrix}
	-1 & 0 & 0 & 0 \\
	0 & 0 & 0 & -1 \\
	0 & 0 & -1 & 0 \\
	0 & -1 & 0 & 0
\end{pmatrix}.
$$
\textbf{\textsf{Case (ii).}} \emph{$R_*H=-2H+E_1+E_2+E_3$, that is, 
$$
R_*=\begin{pmatrix}
	-2 & a_1 & a_2 & a_3 \\
	1 & b_1 & b_2 & b_3 \\
	1 & c_1 & c_2 & c_3 \\
	1 & d_1 & d_2 & d_3
\end{pmatrix}.$$}

By \eqref{eq: C1}, we obtain, for $1\le i\le 3$
$$
0=(-H)\bullet E_i = R_*(-H)\bullet R_*E_i = 2a_i +b_i +c_i +d_i.
$$
It thus follows from \eqref{eq: SC} that $R_*E_i\in\{-S_{12},\, -S_{13},\, -S_{23}\}$.\medskip

\noindent\textsf{Subcase (i).} \emph{$R_*E_1=-S_{23}$.}
In this case, there are two possibilities:
$$
(R_*E_2, R_*E_3) = (-S_{13}, -S_{12})\quad\text{or}\quad (R_*E_2, R_*E_3) = (-S_{12}, -S_{13}),
$$
Accordingly, $R_*$ is represented, respectively, by
$$
\begin{pmatrix}
	-2 & -1 & -1 & -1 \\
	1 & 0 & 1 & 1 \\
	1 & 1 & 0 & 1 \\
	1 & 1 & 1 & 0
\end{pmatrix}\quad\text{or}\quad
\begin{pmatrix}
	-2 & -1 & -1 & -1 \\
	1 & 0 & 1 & 1 \\
	1 & 1 & 1 & 0 \\
	1 & 1 & 0 & 1
\end{pmatrix}.
$$
\textsf{Subcase (ii).} \emph{$R_*E_1=-S_{13}$.}
There are two possibilities:
$$
(R_*E_2, R_*E_3) = (-S_{23}, -S_{12})\quad\text{or}\quad (R_*E_2, R_*E_3) = (-S_{12}, -S_{23}).
$$
The latter is ruled out, since the corresponding matrix 
$$
\begin{pmatrix}
	-2 & -1 & -1 & -1 \\
	1 & 1 & 1 & 0 \\
	1 & 0 & 1 & 1 \\
	1 & 1 & 0 & 1
\end{pmatrix}
$$
is not an involution, equivalently, it violates \eqref{eq: C2}.
Therefore, we obtain
$$
R_*=
\begin{pmatrix}
	-2 & -1 & -1 & -1 \\
	1 & 1 & 0 & 1 \\
	1 & 0 & 1 & 1 \\
	1 & 1 & 1 & 0
\end{pmatrix}.
$$
\textsf{Subcase (iii).} \emph{$R_*E_1=-S_{12}$.}
The same argument gives the two possibilities:
$$
(R_*E_2, R_*E_3) = (-S_{13}, -S_{23})\quad\text{or}\quad (R_*E_2, R_*E_3) = (-S_{23}, -S_{13}),
$$
where the latter case is excluded by \eqref{eq: C2}.
Hence, we obtain
$$
R_*=
\begin{pmatrix}
	-2 & -1 & -1 & -1 \\
	1 & 1 & 1 & 0 \\
	1 & 1 & 0 & 1 \\
	1 & 0 & 1 & 1
\end{pmatrix}.
$$
This completes the proof.
\end{proof}

\section{Kalinin spectral sequence}\label{sec: kalinin}
In this section, we discuss the Kalinin spectral sequence to prove Proposition~\ref{thm: b0b1formula}, which establishes a relation between the homological action of an involution and the topology of the ambient space and the fixed point set.


We start by explaining the Galois maximality of smooth involutions, which is a key ingredient to proving Proposition~\ref{thm: b0b1formula}.
Let $X$ be a closed connected smooth four-manifold, and let $c\colon X\to X$ be a smooth involution whose fixed locus $F=\Fix(c)$ is nonempty.
We write $c_*^{\Z_2}\colon H_*(X;\Z_2)\to H_*(X;\Z_2)$.
Recall that \emph{Kalinin's spectral sequence} of $(X,c)$ is a $\Z$-graded
spectral sequence $\big(E^r_p,\ d^r_p\colon E^r_p\to E^r_{p+r-1}\big)_{r\ge 1}$
with
\begin{align*}
  E^1_p = H_p(X;\Z_2), \quad d^1_p=\id+c_*^{\Z_2}\colon H_p(X;\Z_2)\to H_p(X;\Z_2)\quad \text{and}\quad 
  E^2_p = \frac{\ker(\id+c_*^{\Z_2})}{\image(\id+c_*^{\Z_2})},
\end{align*}
which converges to the total homology $H_*(F;\Z_2)=\bigoplus_{i=0}^{\dim F}H_i(F;\Z_2)$.
More precisely, $E^\infty_p$ is the $p$-th graded piece of the Kalinin filtration of $H_*(F;\Z_2)$, so that
$\sum_{p=0}^{\dim X}\dim E^\infty_p=\dim H_*(F;\Z_2)$.
We refer to \cite{Ka91}, \cite[Section~1.5]{DeItKh00}, and \cite[Appendix~A.2]{DeKh00} for details.
The involution $c$ is called \emph{Galois maximal} if the Kalinin spectral sequence
degenerates at the $E^2$-page, that is, $d^r=0$ for all $r\ge 2$, or
equivalently $E^2_*=E^\infty_*$.
We shall use the following two properties of Kalinin's spectral sequence:
\begin{enumerate}
\item[(K1)] (\emph{Invariant cycles are permanent},
  \cite[Corollary~5.1.3]{DeKh96})\refstepcounter{Koneitem}\label{eq: K1}
  If a class $\alpha\in H_p(X;\Z_2)$ is represented by a $c$-invariant cycle,
  then $\alpha$ is a permanent cycle, that is, it determines a class in $E^r_p$ for
  every $r\ge 1$, and $d^r_p$ vanishes on this class for every $r\ge 1$.
\item[(K2)] (\emph{Kalinin duality}, \cite[Corollary~2.4.2]{DeItKh00})\refstepcounter{Ktwoitem}\label{eq: K2}
  Let $n=\dim X=4$. For every $1\le r\le\infty$ and every $p$, the intersection
  pairing of $X$ induces a non-degenerate bilinear pairing
$$
    \langle\cdot,\cdot\rangle\colon E^r_p\otimes E^r_{n-p}\longrightarrow\Z_2
$$
  such that
$$
    \langle d^r_p(\alpha),\beta\rangle=\langle \alpha, d^r_{n-p-r+1}(\beta)\rangle
    \qquad\text{for all } \alpha\in E^r_p,\ \beta\in E^r_{n-p-r+1}.
$$
\end{enumerate}

An analogue of the following result can be found in \cite[Section~5.3]{Kr83}.
\begin{proposition}\label{prop: gm_inv}
  If $H_1(X;\Z_2)=0$, then $c$ is Galois maximal.
\end{proposition}

\begin{figure*}[h!]
\centering
\begin{tikzpicture}[
    x=2cm, y=2.5cm,
    term/.style={draw, rectangle, minimum width=1.4cm, minimum height=0.75cm, inner sep=2pt},
    zero/.style={term, draw=gray, densely dashed, text=gray},
    trivial/.style={->, >=stealth, gray, densely dashed},
    stepthree/.style={->, >=stealth, very thick},
    stepfour/.style={->, >=stealth, very thick, densely dotted},
    lab/.style={font=\footnotesize, fill=white, inner sep=1pt}, scale=0.85
  ]
  \newcommand{\pagerow}[6]{%
    \node at (-0.75,#2) {#3};
    \node[term] (#1-0) at (0,#2) {#4};
    \node[zero] (#1-1) at (1,#2) {$0$};
    \node[term] (#1-2) at (2,#2) {#5};
    \node[zero] (#1-3) at (3,#2) {$0$};
    \node[term] (#1-4) at (4,#2) {#6};
  }

  \foreach \p in {0,...,4} \node at (\p,0.4) {$p=\p$};

  \pagerow{E2}{0}{$E^2$}{$\Z_2\cdot[x]$}{$E^2_2$}{$E^2_4$}
  \pagerow{E3}{-1}{$E^3$}{$\Z_2\cdot[x]$}{$E^3_2$}{$E^3_4$}
  \pagerow{E4}{-2}{$E^4$}{$\Z_2\cdot[x]$}{$E^4_2$}{$E^4_4$}
  \pagerow{E5}{-3}{$E^5$}{$\Z_2\cdot[x]$}{$E^5_2$}{$E^5_4$}

  \foreach \a/\b in {0/1,1/2,2/3,3/4}
    \draw[trivial] (E2-\a.south) to[out=-50,in=-130] (E2-\b.south);

  \draw[stepthree] (E3-0.north) to[out=35,in=145]
    node[lab, pos=0.5] {$d^3_0$} (E3-2.north);
  \draw[stepfour] (E3-2.north) to[out=35,in=145]
    node[lab, pos=0.5] {$d^3_2$} (E3-4.north);
  \draw[trivial] (E3-1.south) to[out=-35,in=-145] (E3-3.south);

  \draw[trivial] (E4-0.south) to[out=-28,in=-152] (E4-3.south);
  \draw[trivial] (E4-1.south) to[out=-22,in=-158] (E4-4.south);

  \draw[stepthree] (E5-0.north) to[out=15,in=165]
    node[lab, pos=0.5] {$d^5_0$} (E5-4.north);


  \begin{scope}[shift={(-0.3,-3.4)}]
    \draw[stepthree] (0,0) -- (0.45,0);
    \node[anchor=west, font=\footnotesize] at (0.5,0)
      {vanishes, since $[x]$ is a permanent cycle};
    \draw[stepfour] (0,-0.2) -- (0.45,-0.2);
    \node[anchor=west, font=\footnotesize] at (0.5,-0.2)
      {vanishes by Kalinin duality and $d_0^3=0$};
    \draw[trivial] (0,-0.4) -- (0.45,-0.4);
    \node[anchor=west, font=\footnotesize] at (0.5,-0.4)
      {vanishes, since source or target is zero};
  \end{scope}
\end{tikzpicture}
\caption{Kalinin's spectral sequence used in the proof of Proposition~\ref{prop: gm_inv}}	
\label{fig: kalinin}
\end{figure*}
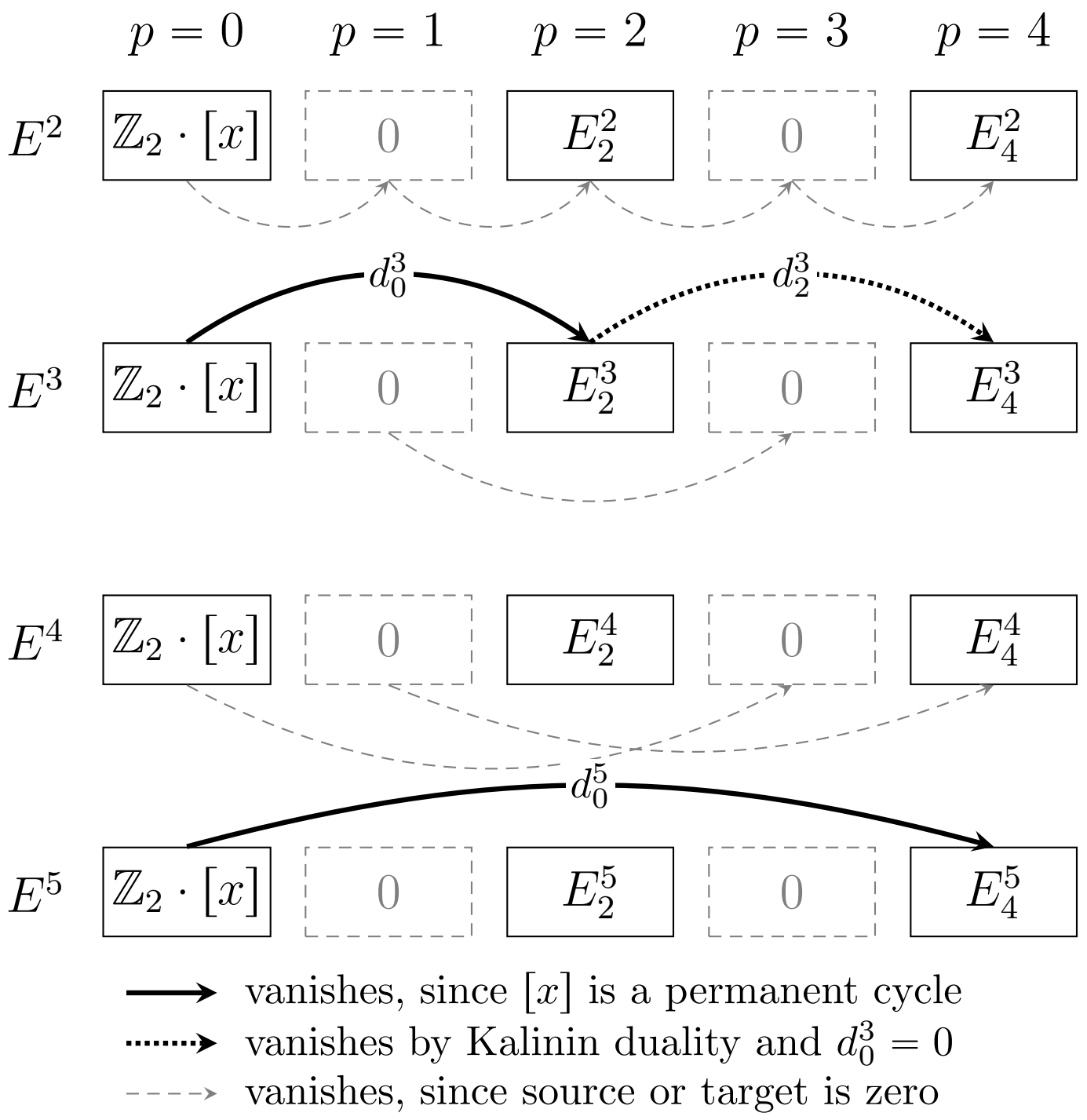

\begin{proof}
By Poincar\'{e} duality, we obtain $H_3(X;\Z_2)=0$, and hence $E^1_1=E^1_3=0$.
Since each
$E^r_p$ is a subquotient of $E^1_p$, it follows that $E^r_1=E^r_3=0$ for all
$r\ge 1$. Moreover, $E^r_p=0$ for $p<0$ or $p>4$, because $\dim X=4$.
Let $r\ge 2$.
The differential $d^r_p\colon E^r_p\to E^r_{p+r-1}$ can be
nonzero only if both $p$ and $p+r-1$ belong to $\{0,2,4\}$.
This implies that $r-1\in\{2,4\}$, so the only differentials that may be nonzero are
$$
  d^3_0\colon E^3_0\to E^3_2,\qquad
  d^3_2\colon E^3_2\to E^3_4,\qquad
  d^5_0\colon E^5_0\to E^5_4.
$$
Since $F\neq\varnothing$, choose a point $x\in F$.
As $X$ is connected,
$H_0(X;\Z_2)\cong\Z_2$ is generated by the class $[x]$.
The $0$-cycle $x$ is
$c$-invariant because $c(x)=x$, so $[x]$ is a permanent cycle by \eqref{eq: K1}.
For each $r\ge 2$, no differential hits $E^r_0$ for degree reasons, and for $r=1$ the differential $d^1_0=\id+c_*\colon H_0(X;\Z_2)\to H_0(X;\Z_2)$ is zero, since $c_*$ acts trivially on $H_0(X;\Z_2)$.
This implies that $E^r_0$ is generated by the class $[x]$ for all $r\ge 1$.
Since $d^r_0$ vanishes on the class $[x]$ for all $r\ge 1$,   we have $d^r_0=0$.
In particular, $d^3_0=0$ and $d^5_0=0$.
It remains to show that $d^3_2$ vanishes.
Applying \eqref{eq: K2} with $n=4$, $r=3$, and $p=2$ (so that $n-p-r+1=0$), we obtain for $\alpha\in E^3_2$ and $\beta\in E^3_0$,
$$
  \langle d^3_2(\alpha),\beta\rangle=\langle\alpha,d^3_0(\beta)\rangle=0.
$$
Since Kalinin's intersection pairing $E^3_4\otimes E^3_0\to\Z_2$ is non-degenerate, it follows that $d^3_2(\alpha)=0$ for every $\alpha\in E^3_2$, that is, $d^3_2=0$.
Therefore, all differentials $d^r$ vanish for $r\ge 2$.
A schematic overview of the proof is depicted in Figure~\ref{fig: kalinin}.
\end{proof}

\begin{remark}
Let $c\colon X\to X$ be a smooth involution on a closed connected smooth
four-manifold, and let $F=\Fix(c)$. Since each $E^\infty_i$ is a subquotient
of $E^2_i$, Kalinin's spectral sequence yields the Borel--Swan inequality, see \cite[Corollary~1.2.3]{DeItKh00},
$$
  \dim H_*(F;\Z_2)=\sum_{i=0}^{4}\dim E^\infty_i
  \le\sum_{i=0}^{4}\dim
  \frac{\ker\big(\id+c_*^{\Z_2}\colon H_i(X;\Z_2)\to H_i(X;\Z_2)\big)}
       {\image\big(\id+c_*^{\Z_2}\colon H_i(X;\Z_2)\to H_i(X;\Z_2)\big)},
$$
with equality if and only if $c$ is Galois maximal.
In the situations considered in Section~\ref{sec: connectedness}, this inequality suffices to show that every real Lagrangian in a toric del Pezzo surface is connected, instead of using \eqref{eq: b0b1formula}.
\end{remark}

We are now in a position to prove Proposition~\ref{thm: b0b1formula}.
\begin{proof}[Proof of Proposition~\ref{thm: b0b1formula}]
Since $L$ is the fixed locus of an anti-symplectic involution, which is nonempty, it is a closed Lagrangian surface, and by Poincar\'{e} duality,
\begin{equation}\label{eq: kal2}
\chi(L) = 2b_0(L) - b_1(L)\qquad\text{and}\qquad
\sum_{i=0}^2b_i(L) = 2b_0(L)+b_1(L).    
\end{equation}
Hence, $b_0(L)=\frac{1}{4}(\chi(L)+\sum_{i=0}^2 b_i(L))$ and $b_1(L)=\frac{1}{2}(\sum_{i=0}^2b_i(L) - \chi(L))$.
Note that $b_3(X)=0$, since $b_1(X)=0$.
It follows from Proposition~\ref{prop: gm_inv} that $R$ is Galois maximal, and hence $E^\infty_*=E^2_*$.
Comparing total dimensions, we obtain
\begin{equation}\label{eq: kal1}
\begin{aligned}
	\sum_{i=0}^2b_i(L) &= \dim H_*(L;\Z_2) = \dim \ker(\id+R^{\Z_2}_*) - \dim \image(\id+R^{\Z_2}_*) \\
    &= \dim \ker(\id+R_*^{\Z_2}) -\sum_{i=0}^4\dim \image(\id+R_*^{\Z_2}|_{H_i(X;\Z_2)})\\
    &= \dim \ker(\id+R_*^{\Z_2}) - (\underbrace{b_1(X) + b_3(X)}_{=\, 0} + a(R)) \\
	&= \dim \ker(\id+R^{\Z_2}_*) - a(R).
\end{aligned}	
\end{equation}
We next compute that
\begin{equation}\label{eq: kal3}
\begin{aligned}
	\dim \ker(\id+R^{\Z_2}_*) &= \sum_{i=0}^4 \dim \ker(\id+R^{\Z_2}_*|_{H_i(X;\Z_2)}) \\
	&= b_0(X) + b_4(X) + (b_2(X) - a(R)) \\
	&= \sum_{i=0}^4b_i(X) - a(R).
\end{aligned}	
\end{equation}
By Lefschetz trace theorem, we have
\begin{equation}\label{eq: kal4}
\begin{aligned}
\chi(L) &= \sum_{i=0}^4	(-1)^i \tr(R_*^\Q\colon H_i(X;\Q)\to H_i(X;\Q)) \\
&= b_0(X) + b_4(X) + \underbrace{\tr(R_*^\Q\colon H_2(X;\Q)\to H_2(X;\Q))}_{=\, b_2^{+1}(R)-b_2^{-1}(R)\, =\, b_2(X)-2b_2^{-1}(R)} \\
&= \sum_{i=0}^4 b_i(X) - 2b_2^{-1}(R).
\end{aligned}	
\end{equation}
Combining \eqref{eq: kal2}, \eqref{eq: kal1}, \eqref{eq: kal3}, and \eqref{eq: kal4}, we derive the formula \eqref{eq: b0b1formula}, as sought.
\end{proof}

\section{Connectedness of real Lagrangians in toric del Pezzo surfaces}
\label{sec: connectedness}

Combining the information on the homological action we have found in Proposition~\ref{thm: R_obstr} with Proposition~\ref{thm: b0b1formula}, we show:

\begin{proposition}
    \label{prop: connected}
    Every real Lagrangian in a toric del Pezzo surface is connected.
\end{proposition}

Our proof treats all cases uniformly, although some can be handled by more elementary arguments, see the discussion in Remarks~\ref{rem: conn_D3} and~\ref{rem: conn_D0D1Q}. Since the homology group $H_2(X)$ is torsion-free, $R_*=R_*^\Q=R_*\otimes \Q$ holds for any anti-symplectic involution $R$ of $X$.

\begin{proof}[Proof of Proposition~\ref{prop: connected}]
We illustrate the main idea in the case $X=\D_3$; the remaining cases are analogous and simpler.\medskip

\noindent\textbf{Case 1: $\D_3$.}
Let $R$ be an anti-symplectic involution of $\D_3$ with $L=\Fix(R)\ne\varnothing$.
Suppose that $R_*$ is of one of the three homological actions of $S^2$-type.
For example, consider
$$
R_*=\begin{pmatrix}
	-2 & -1 & -1 & -1 \\
	1 & 0 & 1 & 1 \\
	1 & 1 & 1 & 0 \\
	1 & 1 & 0 & 1
\end{pmatrix}.
$$
For this action, we obtain
$$
\id+R_*^{\Q}=\begin{pmatrix}
	-1 & -1 & -1 & -1 \\
	1 & 1 & 1 & 1 \\
	1 & 1 & 2 & 0 \\
	1 & 1 & 0 & 2
\end{pmatrix},\qquad
\id+R^{\Z_2}_*=\begin{pmatrix}
	1 & 1 & 1 & 1 \\
	1 & 1 & 1 & 1 \\
	1 & 1 & 0 & 0 \\
	1 & 1 & 0 & 0
\end{pmatrix}.
$$
It follows that $b_2^{-1}(R)=\dim\ker(\id+R_*^{\Q})=2$ and $a(R)=\dim\image(\id+R_*^{\Z_2})=2$. 
Therefore, Proposition~\ref{thm: b0b1formula} gives $b_0(L)=1$, that is, $L$ is connected.
For either of the other two actions of $S^2$-type, the corresponding matrix $\id+R_*^{\mathbb{Q}}$ is obtained from the above one by
interchanging the corresponding rows and columns.
Hence, the values of
$b_2^{-1}(R)$ and $a(R)$ remain unchanged.

For the other types of homological actions, the same calculation yields $b_0(L)=1$, and the results are summarised in Table~\ref{tab: D3}.\medskip

\begin{table}[hbt]
\centering
{\small
  \begin{tabular}{|c|c|c|c|c|}
  \hline
    $\Fix(R)$ & $\mathds{1}+R_*^\Q$ & $\mathds{1}+R_*^{\Z_2}$ & $b_2^{-1}(R)$ & $a(R)$\\ 
    \hline\rule{0pt}{3ex}
   $S^2$ & $\begin{pmatrix}
	-1 & -1 & -1 & -1 \\
	1 & 1 & 1 & 1 \\
	1 & 1 & 2 & 0 \\
	1 & 1 & 0 & 2
\end{pmatrix}$ & $\begin{pmatrix}
	1 & 1 & 1 & 1 \\
	1 & 1 & 1 & 1 \\
	1 & 1 & 0 & 0 \\
	1 & 1 & 0 & 0
\end{pmatrix}$ & 2 & 2 \\\hline\rule{0pt}{3ex}
    $T^2$ & $\begin{pmatrix}
	-1 & -1 & -1 & -1 \\
	1 & 1 & 1 & 1 \\
	1 & 1 & 1 & 1 \\
	1 & 1 & 1 & 1
\end{pmatrix}$ & $\begin{pmatrix}
	1 & 1 & 1 & 1 \\
	1 & 1 & 1 & 1 \\
	1 & 1 & 1 & 1 \\
	1 & 1 & 1 & 1
\end{pmatrix}$ & 3 & 1\\\hline\rule{0pt}{3ex}
    $\#_2\R P^2$ & $\begin{pmatrix}
	0 & 0 & 0 & 0 \\
	0 & 1 & -1 & 0 \\
	0 & -1 & 1 & 0 \\
	0 & 0 & 0 & 0
\end{pmatrix}$ & $\begin{pmatrix}
	0 & 0 & 0 & 0 \\
	0 & 1 & 1 & 0 \\
	0 & 1 & 1 & 0 \\
	0 & 0 & 0 & 0
\end{pmatrix}$ & 3 & 1\\\hline\rule{0pt}{3ex}
    $\#_4\R P^2$ & $\boldsymbol{0}_4$ & $\boldsymbol{0}_4$ & 4 & 0\\\hline
  \end{tabular}}
  \caption{Computing $b_2^{-1}(R)$ and $a(R)$ on $\D_3$. Here, $\boldsymbol{0}_n$ denotes the zero matrix of size~$n$.}
  \label{tab: D3}
\end{table}
\noindent\textbf{Case 2: $\D_0$, $\D_1$, $\D_2$, and $Q$.}
Table~\ref{tab: exceptforD3} summarises the computations. The arguments are similar to, but easier than in the case of $\D_3$. \end{proof}

\begin{table}[hbt]
\centering
{\small
  \begin{tabular}{|c||c|c|c|c|c|}
  \hline
    $X$ & $\Fix(R)$ & $\mathds{1}+R_*^\Q$ & $\mathds{1}+R_*^{\Z_2}$ & $b_2^{-1}(R)$ & $a(R)$\\ 
    \hline\rule{0pt}{3ex}
   $Q$ & $S^2$ & $\begin{pmatrix}
	1 & -1 \\
	-1 & 1
\end{pmatrix}$ & $\begin{pmatrix}
	1 & 1 \\
	1 & 1
\end{pmatrix}$ & 1 & 1 \\\cline{2-6}\rule{0pt}{3ex}
   & $T^2$ & $\boldsymbol{0}_2$ & $\boldsymbol{0}_2$ & 2 & 0 \\\hline\rule{0pt}{3ex}
$\D_0$ & $\R P^2$ & $\boldsymbol{0}_1$ & $\boldsymbol{0}_1$ & 1 & 0 \\\hline\rule{0pt}{3ex} 
    $\D_1$ & $\#_2\R P^2$ & $\boldsymbol{0}_2$ & $\boldsymbol{0}_2$ & 2 & 0 \\\hline\rule{0pt}{3ex}
    $\D_2$ & $\R P^2$ & $\begin{pmatrix}
	0 & 0 & 0 \\
	0 & 1 & -1 \\
	0 & -1 & 1
\end{pmatrix}$ & $\begin{pmatrix}
	0 & 0 & 0 \\
	0 & 1 & 1 \\
	0 & 1 & 1
\end{pmatrix}$ & 2 & 1\\\cline{2-6}\rule{0pt}{3ex}
     & $\#_3\R P^2$ & $\boldsymbol{0}_3$ & $\boldsymbol{0}_3$ & 3 & 0\\\hline
  \end{tabular}}
  \caption{Computing $b_2^{-1}(R)$ and $a(R)$ on $Q$, $\D_0$, $\D_1$ and $\D_2$. 
  }
  \label{tab: exceptforD3}
\end{table}

\begin{remark}\label{rem: conn_D3}
Smith theory does not exclude the following configurations of disconnected real Lagrangians in $\D_3$:
$$
S^2\sqcup S^2\sqcup S^2,\quad S^2\sqcup S^2, \quad \R P^2\sqcup\R P^2,\quad S^2\sqcup T^2,\quad S^2\sqcup \#_2\R P^2.
$$
The first two configurations have Euler characteristics
$$
\chi(S^2\sqcup S^2\sqcup S^2)=6 \quad \text{and} \quad \chi(S^2\sqcup S^2)=4
$$
which are not possible values for the Euler characteristic of a real Lagrangian, by Proposition~\ref{thm: R_obstr} and Lefschetz trace theorem.
By \cite[Theorem~2.13]{Ad26}, there is no disjoint union of two (not necessarily real) Lagrangian $\R P^2$ in $\D_3$, and hence the configuration $\R P^2\sqcup \R P^2$ is not possible.
It therefore remains to rule out the two configurations:
$$
S^2\sqcup T^2\quad\text{and}\quad S^2\sqcup \#_2\R P^2
$$
for which we essentially need Propositions~\ref{thm: R_obstr} and \ref{thm: b0b1formula}.
\end{remark}

\begin{remark}\label{rem: conn_D0D1Q}
Connectedness of real Lagrangians in $\D_0$, $\D_1$, and $Q$ can be shown without invoking Propositions~\ref{thm: R_obstr} and \ref{thm: b0b1formula}.
First, Smith theory implies that every real Lagrangian in $\D_0$ is diffeomorphic to $\R P^2$.
For either $\D_1$ or $Q$, Smith theory does not exclude the possibility that a real Lagrangian is a
disjoint union of two Lagrangian spheres $S^2\sqcup S^2$.
To rule out this possibility, we first note that $\D_1$ contains no Lagrangian sphere; every Lagrangian sphere has self-intersection number $-2$ by the Weinstein neighborhood theorem,
whereas $\D_1$ has no such homology class.
Next, any two Lagrangian spheres in $Q$ must intersect, since every Lagrangian sphere in $Q$ represents the homology class $\pm(\alpha-\beta)\in H_2(Q)$.
\end{remark}


\section{Diffeomorphism types and homological actions} \label{sec: diffeotypes}

In this section we match homological actions with diffeomorphism types of the fixed point set, provided the latter is non-empty. The fixed point-free case will be treated in Section~\ref{sec: emptyfix}. 

\begin{proposition}
    \label{prop: correspondence}
    Let $R$ be an anti-symplectic involution of a toric del Pezzo surface $X$ with non-empty fixed point set. In any line of Table~\ref{tab: main_result}, $\Fix(R)$ is diffeomorphic to one of the entries of the second column (excluding the empty set) if and only if $R_*$ is given by one of the matrices in the third column.
\end{proposition}


\begin{proof}
We split the proof into several steps.\medskip

\noindent\textbf{Case 1: $\D_0$ and $\D_1$.} For these del Pezzo surfaces, both the diffeomorphism type of the real Lagrangian and the homological action are uniquely determined, yielding a correspondence between them.\medskip

\noindent\textbf{Case 2: $Q$ and $\D_2$.} \label{sec: Q_D2_Lef}
For $X=Q$, there are two diffeomorphism types of real Lagrangians, namely $S^2$ and~$T^2$, which can be distinguished by their Euler characteristics $\chi(S^2)=2\ne 0=\chi(T^2)$.
By Lefschetz trace theorem with Proposition~\ref{thm: R_obstr}, the diffeomorphism type of $\Fix(R)$ is determined by the homological action $R_*$:\vspace{-0.2cm}
\begin{align*}
\Fix(R)\cong S^2\quad &\iff \quad \chi(\Fix(R))=2\quad \iff\quad R_*=\begin{pmatrix}
0 & -1 \\
-1 & 0
\end{pmatrix}, \\
\Fix(R)\cong T^2\quad &\iff \quad \chi(\Fix(R))=0\quad \iff\quad R_*=\begin{pmatrix}
-1 & 0 \\
0 & -1
\end{pmatrix}.
\end{align*}
The case of $X=\D_2$ is treated in the same way.\medskip

\noindent\textbf{Case 3: $\D_3$.}
We begin by recalling the classification of the diffeomorphism types of real Lagrangians in~$\D_3$.
By \cite[Theorem~D]{BrKiMo23} and Proposition~\ref{prop: connected}, if $L$ is a real Lagrangian in $\D_3$, then it is diffeomorphic to one of $S^2$, $T^2$, $\#_2\R P^2$, and $\#_4\R P^2$.
For the cases $S^2$ and $\#_4\R P^2$, the correspondence between the diffeomorphism type of $L$ and the homological action of $R$ follows from Proposition~\ref{thm: R_obstr} and Lefschetz trace theorem, as in Case 2 above:
\begin{lemma}
Let $R$ be an anti-symplectic involution of $\D_3$ with $L=\Fix(R)\ne \varnothing$.
For each $\heartsuit\in\{S^2,\, \#_4\R P^2\}$, the real Lagrangian $L$ is diffeomorphic to $\heartsuit$ if and only if $R_*$ is of $\heartsuit$-type.
\end{lemma}
The remaining cases, namely $T^2$ and $\#_2\R P^2$, require a more delicate argument, since these surfaces have the same Euler characteristic.
To this end, we use Arnold lemma, and we describe its smooth version, see \cite[Lemma~3]{Ar71} or \cite[Lemma~2.5.8]{DeItKh00}.
Let $c\colon X\to X$ be an orientation-preserving smooth involution of a closed oriented smooth four-manifold.
The \emph{twisted intersection form} of $(X,c)$ is defined as the non-degenerate symmetric pairing
\begin{align*}
\Phi_c\colon H_2(X;\Z_2)\otimes H_2(X;\Z_2)\to \Z_2,\quad\Phi_c(\alpha,\beta) = \alpha\bullet c_*\beta.
\end{align*}
The homology class $w\in H_2(X;\Z_2)$ satisfying $\Phi_c(w,\alpha)=\Phi_c(\alpha,\alpha)$ for all $\alpha\in H_2(X;\Z_2)$ is called the \emph{characteristic class} of $c$.
\begin{lemma}[Arnold]\label{lem: arnold}
If $\dim \Fix(c)= 2$, then the characteristic class of the twisted intersection form $\Phi_c$ is equal to the $\Z_2$-fundamental class $[\Fix(c)]_{\Z_2}$ of the fixed locus of~$c$.
\end{lemma}
Using this lemma, we derive the following result:
\begin{lemma}
Let $R$ be an anti-symplectic involution of $\D_3$ with $L=\Fix(R)\ne \varnothing$.
For each $\heartsuit\in\{T^2,\, \#_2\R P^2\}$, the real Lagrangian $L$ is diffeomorphic to $\heartsuit$ if and only if $R_*$ is of $\heartsuit$-type.
\end{lemma}
\begin{proof}
By Lefschetz trace theorem together with the known classification of real Lagrangians in $\D_3$ (see \cite[Theorem~D]{BrKiMo23}), the trace of the homological action $R_*$ on $H_2(\D_3)$ equals $-2$ if and only if $L$ is diffeomorphic to either $T^2$ or $\#_2\R P^2$, exactly when the Euler characteristic vanishes.
Among the maps in $\D_3$ listed in Table~\ref{tab: main_result}, the maps with trace $\tr=-2$ are precisely those of $T^2$-type or $\#_2\R P^2$-type.
It thus suffices to consider the case $\heartsuit=T^2$.\vspace{0.2cm}\\
($\Rightarrow$) Assume by contradiction that $R_*$ is not of $T^2$-type, equivalently, $R_*$ is of $\#_2\R P^2$-type.
Since $L=\Fix(R)\cong T^2$ is orientable, the $\Z$-fundamental class $[L]_{\Z}\in H_2(\D_3)$ is well-defined.
Moreover, $R_*[L]_{\Z}=[R(L)]_{\Z}=[L]_{\Z}$.
We point out that if $[L]_{\Z}=(a,*,*,*)^t$ for $a\in \Z$, then $a=0$, since $R_*(a,*,*,*)^t=(-a,*,*,*)^t=(a,*,*,*)^t$.
In particular, we have $[L]_{\Z_2}=(0,*,*,*)^t\in H_2(\D_3;\Z_2)$.
On the other hand, the Arnold lemma (Lemma~\ref{lem: arnold}) implies that, writing $e_1=(1,0,0,0)^t\in H_2(\D_3;\Z_2)\cong \Z_2^4$, we have
$$
\Phi_R\big([L]_{\Z_2}, e_1\big) = \Phi_R(e_1,e_1).
$$
Since $R_*e_1=e_1 \in H_2(\D_3;\Z_2)$ for every $\#_2\R P^2$-type map, it follows that
$$
[L]_{\Z_2}\bullet e_1 = [L]_{\Z_2}\bullet R_*e_1 = e_1 \bullet R_*e_1 = e_1\bullet e_1 = 1.
$$
This yields that $[L]_{\Z_2}=(1,*,*,*)$, which is a contradiction.\vspace{0.2cm}\\
($\Leftarrow$) Suppose that $R_*$ is of $T^2$-type.
Let $e_1,e_2,e_3,e_4\in H_2(\D_3;\Z_2)\cong \Z_2^4$ denote the standard basis vectors.
Since $e_i\bullet R_*e_i=0$ for all $i$, it follows from the Arnold lemma that
$$
[L]_{\Z_2}\bullet e_i = R_*[L]_{\Z_2}\bullet R_*e_i = [L]_{\Z_2}\bullet R_*e_i = e_i\bullet R_*e_i = 0.
$$
This implies that $[L]_{\Z_2}=0$, which is equivalent to $\alpha\bullet R_*\alpha =0$ for all $\alpha\in H_2(\D_3;\Z_2)$.
Arguing by contradiction, we may assume that $L$ is non-orientable.
Then, the proof of \cite[Lemma~4.4]{Ki21} yields an $R$-invariant closed surface $S\subset \D_3$ such that $[S]_{\Z_2}\bullet [S]_{\Z_2}=1$.
The construction of $S$ is sketched as follows: choose an embedded loop $\gamma \subset L$ such that $[\gamma]\bullet_L[\gamma]=1\mod 2$, where $\bullet_L$ is the intersection pairing on $L$.
Pick a membrane $\Sigma\subset X$ with $\p \Sigma=\gamma$, that is, $\Sigma\subset X$ is a connected oriented surface such that $\Sigma$ intersects cleanly along $\gamma$ and transversely elsewhere.
Then the union $S:=\Sigma\cup R(\Sigma)$ is the $R$-invariant closed surface such that $[S]_{\Z_2}\bullet [S]_{\Z_2}=[\gamma]\bullet_L [\gamma]=1\mod 2$, as sought.
Noting that $R_*[S]_{\Z_2}=[R(S)]_{\Z_2}=[S]_{\Z_2}$, we verify that
$$
0 = [S]_{\Z_2} \bullet R_*[S]_{\Z_2} = [S]_{\Z_2} \bullet [S]_{\Z_2} = 1,
$$
which is a contradiction.
\end{proof}
\noindent This finishes the proof of Proposition~\ref{prop: correspondence}.
\end{proof}

\section{Fixed point-free case} \label{sec: emptyfix}

We now discuss in which cases the fixed point set can be empty and match these cases with homological actions:
\begin{proposition}
\label{prop: corresp-empty}
Let $R$ be an anti-symplectic involution on a toric del Pezzo surface $X$ with empty fixed point locus. Then $X$ must be either $Q$ or $\D_3$, and the homological action $R_*$ on $H_2(X)$ must be as listed in Table~\ref{tab: main_result} for $\Fix(R) = \varnothing$.
\end{proposition}

Together with Proposition~\ref{prop: correspondence}, this completes the correspondence between the homological actions of anti-symplectic involutions and the diffeomorphism type of their fixed point sets as claimed in Theorem~\ref{thm: mainA}.\medskip 

By Smith theory, every anti-symplectic involution $R$ of a del Pezzo surface $X$ satisfies $\chi(\Fix(R))=\chi(X)\mod 2$. Thus, if $\chi(X)$ is odd, then it follows that $\chi(\Fix(R))\ne 0$, whence $\Fix(R)$ is not empty. In particular, every anti-symplectic involution of $\D_k$ has a nonempty fixed locus for even $k$. We first prove the following lemma:
\begin{lemma}\label{lem: diag_nonempty}
Let $R$ be an anti-symplectic involution of a del Pezzo surface $X$.
\begin{itemize}
	\item For $X=\D_k$, with $0\le k\le 8$, if there exists an odd diagonal entry of $R_*\colon H_2(X)\to H_2(X)$, then $\Fix(R)$ is nonempty.
	\item For $X=Q$, if $\Fix(R)$ is empty, then $R_*=-\id$ on $H_2(Q)$.
\end{itemize}
\end{lemma}
\begin{proof}
First suppose that the diagonal entry corresponding to $H$ is odd.
Reducing the classes in $H_2(X;\Z_2)$, we can write $R_*H=H+\sum_{i=1}^ka_iE_i$ for some $a_i\in\Z_2$.
By the Arnold lemma (Lemma~\ref{lem: arnold}) and \eqref{eq: C1}, we have
$$
1=H\bullet H=H\bullet R_*H = [\Fix(R)]_{\Z_2}\bullet R_*H = [\Fix(R)]_{\Z_2} \bullet H \mod 2.
$$
Therefore, $[\Fix(R)]_{\Z_2}$ is nonzero, and hence $\Fix(R)$ is nonempty.
Now, if the odd diagonal entry corresponds to some $E_i$, then the same argument applies with $E_i$ in place of $H$.\medskip

\noindent For the case $Q$, since $\Fix(R)=\varnothing$, it follows from Arnold lemma that $A\bullet R_*A=0 \mod 2$ for all $A\in H_2(Q)$.
Specifically, it holds for the basis classes $\alpha,\beta$,  implying that $R_*=-\id$ by Proposition~\ref{thm: R_obstr}.
\end{proof}




We can now turn to the proof.

\begin{proof}[Proof of Proposition~\ref{prop: corresp-empty}]
By Lemma~\ref{lem: diag_nonempty} and Proposition~\ref{thm: R_obstr}, the surface $X$ must be either $Q$ or $\D_3$. If $X=\D_3$, the only matrix in Table~\ref{tab: main_result} whose diagonal entries are all even is the one in the line of $T^2$ and $\varnothing$. If $X=Q$, the same conclusion also follows from the second point of Lemma~\ref{lem: diag_nonempty}.
\end{proof}

\section{Constructions of anti-symplectic involutions}\label{sec: existence}

In this section, we use the lifting theorem \cite[Theorem A]{BrKiMo23} of involutions on the polytope to anti-symplectic involutions on the symplectic toric manifold to prove that every homological action we have discussed can indeed be realized.

\begin{proposition}
\label{prop: construction}
Every matrix in Table~\ref{tab: main_result} is induced by an anti-symplectic
involution whose fixed locus is diffeomorphic to the  surface in the same row -- excluding the case of the empty set for now.
\end{proposition}

\begin{proof}
Let $\mu\colon X\to\Delta \subset \R^2$ be the moment map and let $\sigma$ be an
integral affine involution on $\Delta$. By this we mean that $\sigma \in \GL(2;\Z) \ltimes \R^2$ such that $\sigma(\Delta) = \Delta$, and $\sigma^2 = \id$. By \cite[Theorem A]{BrKiMo23}, there is an anti-symplectic involution $R_\sigma \colon X \to X$ which lifts $\sigma$ in the sense that $\mu\circ R_\sigma=\sigma\circ\mu$. Since furthermore $\mu(\Fix(R_\sigma))=\Fix(\sigma)$, we find that the fixed point set is non-empty. To identify the topological type of each of the fixed point sets, we refer to \cite[Section 7.2]{BrKiMo23}. Let us now compute the action on homology of these lifts.

For an edge $e$ of $\Delta$, write $D_e=\mu^{-1}(e)$ and orient this sphere by the symplectic form. The lift takes the sphere $D_e$ to the sphere $D_{\sigma(e)}$ and reverses symplectic orientations. Thus
\begin{equation}\label{eq: edge-action}
   (R_\sigma)_*[D_e]=-[D_{\sigma(e)}].
\end{equation}
Equipped with this formula, we can now turn to the cases which appear in Table~\ref{tab: main_result}. For $Q$, opposite edges of the square represent the same class. The lift of the identity acts by $-\id$ on $H_2(Q)$, while the lift of a diagonal reflection sends $\alpha$ to $-\beta$ and $\beta$ to $-\alpha$ in the same basis as above.

Since blowing up corresponds to chopping off corners in the respective moment polytope, we obtain the moment polytope of $\D_k$ for $k \in \{1,2,3\}$ by chopping off the corresponding number of corners from the moment triangle of $\CP^2$. These need to have a fixed size in order for the resulting manifold to be monotone. Each new edge represents an exceptional class $E_i$. Any edge in the moment triangle of $\CP^2$ represents the class $H$ of the line and its corresponding edge after the blow up corresponds to the proper transform of the line. Therefore if a corner chopping creates the exceptional class $E_i$ its adjacent edge class $C$ becomes $C - E_i$ after the blow up. See Figure~\ref{fig: edge-classes-D3} for an illustration in the case of $\D_3$. In all cases, the edge classes generate $H_2(\D_k)$; this is actually a general feature of toric symplectic manifolds. The identity symmetry gives $-\id$ for every $0\le k\le 3$. For $\D_2$, we use \eqref{eq: edge-action} to find that the reflection exchanging the two chopped corners acts by $E_1\mapsto-E_2$, and $S_{12} \mapsto -S_{12}$. This yields the matrix in the claim. Let us now move to the case $\D_3$. 

\begin{figure}[htbp]
\centering
\begin{tikzpicture}[x=1.45cm,y=1.45cm,font=\small]
  \draw[densely dashed,gray] (-1,-1) -- (2,-1) -- (-1,2) -- cycle;
  \draw[thick] (0,-1) -- (1,-1) -- (1,0) -- (0,1)
                       -- (-1,1) -- (-1,0) -- cycle;

  \node at ({4/3},{-2/3})  {$E_1$};
  \node at ({-2/3},{4/3})  {$E_2$};
  \node at ({-2/3},{-2/3}) {$E_3$};
  \node[left=2pt]        at (-1,0.5)   {$S_{23}$};
  \node[below=2pt]       at (0.5,-1)   {$S_{13}$};
  \node[above right=1pt] at (0.5,0.5)  {$S_{12}$};
\end{tikzpicture}
\caption{The edge classes of the moment hexagon of $\D_3$. Take for example the edge orthogonal to the diagonal vector $(1,1)$. Before the blow-ups, it represents $H \in H_2(\CP^2)$. After the blow ups, subtract the exceptional classes $E_1$ and $E_2$ of the adjacent blow ups to obtain the edge class $S_{12} = H - E_1 - E_2 \in H_2(\D_3)$. }\label{fig: edge-classes-D3}
\end{figure}
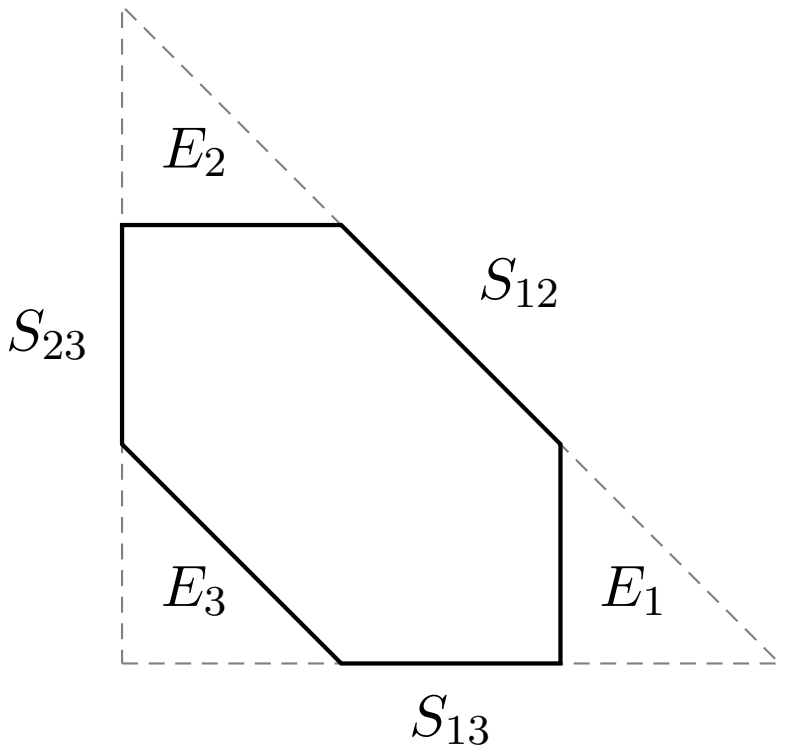

For $\D_3$, see Figure~\ref{fig: edge-classes-D3} for the edge classes. We obtain the cases by lifting the following involutions:
\begin{itemize}
    \item $S^2$-case: lift the three reflections whose symmetry axes pass through two opposite vertices;
    \item $T^2$-case: lift $\sigma = - \id$; 
    \item $\#_2\R P^2$-case: lift the three reflections whose symmetry axis pass through the midpoint of two opposite edges; 
    \item $\#_4\R P^2$-case: lift $\sigma = \id$.
\end{itemize}
The computations establishing the corresponding matrices are elementary. 
\end{proof}

\begin{remark}
    Both the $S^2$- and the $\#_2\R P^2$-cases admit three possible homological actions, which are conjugate to one another by an ambient symplectomorphism. Indeed, take the involutions coming from the lifts of symmetries of the moment polytope as in the above proof of Proposition \ref{prop: construction}. In each of the two cases, the three symmetries are conjugate to one another by integral affine symmetries of the moment polytope. These symmetries lift to symplectomorphisms of the toric manifold via \cite[Lemma 4.3]{BrKiMo23} which can be used to show that the anti-symplectic lifts of the symmetries are conjugate.
\end{remark}

Let us now turn to the existence of the fixed point-free anti-symplectic involutions on $Q$ and $\D_3$. As discussed in the introduction, this is a special case of Proposition~\ref{prop: empty}. 

\begin{proof}[Proof of Proposition~\ref{prop: empty}]
    We start by considering the anti-symplectic involution $R_{-\id}$ coming from \cite{BrKiMo23}, obtained as the lift of the involution $x \mapsto - x$ on the toric moment polytope $\Delta \subset \R^n$. Denoting the toric moment map by $\mu \colon X \rightarrow \Delta$, recall from \cite[Theorem 4.8]{BrKiMo23} that $\mu \circ R_{-\id} = -\mu$, meaning that $R_{-\id}$ acts by $R_{-\id}(\mu^{-1}(b)) = \mu^{-1}(-b)$ on fibres for all $b \in \Delta$. In particular $\Fix(R_{-\id}) \subset \mu^{-1}(0)$, and actually $\Fix(R_{-\id}) = \mu^{-1}(0)$. The idea is to twist $R_{-\id}$ by an element of order two in the torus acting on $X$. Denote by $\psi_{\theta}(x)$ the Hamiltonian torus action by $\theta \in T^n$ applied to $x \in X$ and pick any non-trivial element $\theta_0 \in T^n$ such that $\theta_0^2 = 1 \in T^n$. Now set $R = \psi_{\theta_0} R_{-\id}$. We claim that this is a fixed point free anti-symplectic involution. It is obviously anti-symplectic. To prove that it is an involution, we apply \cite[Proposition 2.5]{BrKiMo23} to $R_{-\id}$. Since $\mu \circ R_{-\id} = -\mu$, it satisfies (2) in Proposition 2.5 with $\sigma = -\id$. We deduce from (1) in the Proposition (note that in \cite{BrKiMo23}, the action is denoted by $\psi_\theta(x) = \theta.x$) that $\psi_{\theta_0} R_{-\id} = R_{-\id} \psi_{\theta_0}$ and conclude that $R^2 = \id$. This shows that $R$ is an anti-symplectic involution. Since the $T^n$-action preserves the fibres of $\mu$, we still find that $\Fix(R) \subset \mu^{-1}(0)$. The action by $\psi_{\theta_0}$ on the fibre $\mu^{-1}(0)$ is by translation and hence it does not have any fixed points and so neither does $R$. 
\end{proof}

By construction $R_* = (R_{-\id})_*$ in the above proof. In particular, $R$ has the same action on homology as the anti-symplectic involution fixing the toric fibre $T^2 = \mu^{-1}(0)$. Together with the results in Sections~\ref{sec: computations},~\ref{sec: connectedness},~\ref{sec: diffeotypes} and~\ref{sec: emptyfix}, this completes the proof of Theorem~\ref{thm: mainA}.

\section{Some non-toric del Pezzo surfaces} \label{sec: D4D5}
We first prove a result for $\D_4$ analogous to Theorem~\ref{thm: mainA}.
The strategy is the same as in the case of toric del Pezzo surfaces, namely finding obstructions to the possible homological actions and applying Proposition~\ref{thm: b0b1formula}, together with the classification of the diffeomorphism types of real Lagrangians. Since $\D_4$ is not toric, we can no longer use \cite[Theorem~A]{BrKiMo23} to construct the involutions and their fixed point sets. This means that our results are purely obstructive in this case.

\begin{proposition}\label{prop: d4_connectedness}
Let $R$ be an anti-symplectic involution of $\D_4$. Then the induced homological action $R_*$ on $H_2(\D_4)$ is one of the matrices in Table~\ref{tab: D4}. Furthermore, the homological action determines the diffeomorphism type of the fixed point set $\Fix(R)$ and vice-versa (up to the choice of matrix in the rightmost column), as in Table~\ref{tab: D4}.
\end{proposition}

In Table~\ref{tab: main_result}, write $S_1,S_2,S_3$ for the matrices listed in the $S^2$-row for $\D_3$ and $T$ for the matrix in its $T^2$-row.
For an $n\times n$ matrix $A$ and $1\le r\le n$, we define the $(n+1)\times (n+1)$ matrix $\widehat{A}^{(r)}$ obtained by inserting a row and a column into $A$ \emph{following} the $r$-th index both of which consist only of zeros, and then setting the newly inserted $(r+1)$-th diagonal entry to be equal to $-1$. For example given
\begin{equation*}
    A = 
        \begin{pmatrix}
            a & b \\
            c & d 
        \end{pmatrix}, \quad \text{we obtain} \quad
    \widehat{A}^{(1)} =
        \begin{pmatrix}
            a & 0 & b \\
            0 & -1 & 0 \\
            c & 0 & d
        \end{pmatrix}; \quad
    \widehat{A}^{(2)} =
        \begin{pmatrix}
            a & b & 0 \\
            c & d & 0 \\
            0 & 0 & -1
        \end{pmatrix}.
\end{equation*}
    
\begin{table}[hbt]
	\centering
{\small
\begin{tabular}{|c|l|}
  \hline
  $\Fix(R)$ & \text{Homological Actions $R_*$ on $H_2(X)$ by Anti-Symplectic Involutions}\\
  \hline\rule{0pt}{3ex}

  $\R P^2$ &
  $\begin{pmatrix}
    -1 & 0 & 0 & 0 & 0\\
    0 & 0 & -1 & 0 & 0\\
    0 & -1 & 0 & 0 & 0\\
    0 & 0 & 0 & 0 & -1\\
    0 & 0 & 0 & -1 & 0
  \end{pmatrix}$
  $\begin{pmatrix}
    -1 & 0 & 0 & 0 & 0\\
    0 & 0 & 0 & -1 & 0\\
    0 & 0 & 0 & 0 & -1\\
    0 & -1 & 0 & 0 & 0\\
    0 & 0 & -1 & 0 & 0
  \end{pmatrix}$
  $\begin{pmatrix}
    -1 & 0 & 0 & 0 & 0\\
    0 & 0 & 0 & 0 & -1\\
    0 & 0 & 0 & -1 & 0\\
    0 & 0 & -1 & 0 & 0\\
    0 & -1 & 0 & 0 & 0
  \end{pmatrix}$\\
  \cline{2-2}\rule{0pt}{3ex}
  & $\ \ \widehat{S}^{(j)}_i\quad\text{for $1\le i\le 3$ and $1\le j\le 4$}$\\
  \hline\rule{0pt}{3ex}

  $\#_3\R P^2$ &
  $\begin{pmatrix}
    -1 & 0 & 0 & 0 & 0\\
    0 & -1 & 0 & 0 & 0\\
    0 & 0 & -1 & 0 & 0\\
    0 & 0 & 0 & 0 & -1\\
    0 & 0 & 0 & -1 & 0
  \end{pmatrix}$
  $\begin{pmatrix}
    -1 & 0 & 0 & 0 & 0\\
    0 & -1 & 0 & 0 & 0\\
    0 & 0 & 0 & -1 & 0\\
    0 & 0 & -1 & 0 & 0\\
    0 & 0 & 0 & 0 & -1
  \end{pmatrix}$
  $\begin{pmatrix}
    -1 & 0 & 0 & 0 & 0\\
    0 & -1 & 0 & 0 & 0\\
    0 & 0 & 0 & 0 & -1\\
    0 & 0 & 0 & -1 & 0\\
    0 & 0 & -1 & 0 & 0
  \end{pmatrix}$\\
  \rule{0pt}{3ex}

  & $\begin{pmatrix}
    -1 & 0 & 0 & 0 & 0\\
    0 & 0 & -1 & 0 & 0\\
    0 & -1 & 0 & 0 & 0\\
    0 & 0 & 0 & -1 & 0\\
    0 & 0 & 0 & 0 & -1
  \end{pmatrix}$
  $\begin{pmatrix}
    -1 & 0 & 0 & 0 & 0\\
    0 & 0 & 0 & -1 & 0\\
    0 & 0 & -1 & 0 & 0\\
    0 & -1 & 0 & 0 & 0\\
    0 & 0 & 0 & 0 & -1
  \end{pmatrix}$
  $\begin{pmatrix}
    -1 & 0 & 0 & 0 & 0\\
    0 & 0 & 0 & 0 & -1\\
    0 & 0 & -1 & 0 & 0\\
    0 & 0 & 0 & -1 & 0\\
    0 & -1 & 0 & 0 & 0
  \end{pmatrix}$\\
  \cline{2-2}\rule{0pt}{3ex}

  & $\ \ \widehat{T}^{(j)}\quad\text{for $1\le j\le 4$}$\\
  \hline\rule{0pt}{3ex}

  $\#_5\R P^2$ &
  $\begin{pmatrix}
    -1 & 0 & 0 & 0 & 0\\
    0 & -1 & 0 & 0 & 0\\
    0 & 0 & -1 & 0 & 0\\
    0 & 0 & 0 & -1 & 0\\
    0 & 0 & 0 & 0 & -1
  \end{pmatrix}$\\
  \hline
\end{tabular}}
\caption{For matrices with trace $-1,-3$, and $-5$, the corresponding values of $(b_2^{-1}(R),a(R))$ are $(3,2)$, $(4,1)$, and $(5,0)$, respectively. The total number of actions is 10+16=26.}
\label{tab: D4}
\end{table}

\begin{proof}[Proof of Proposition~\ref{prop: d4_connectedness}]
We first show that the possible 26 homological actions of anti-symplectic involutions $R$ of $\D_4$ are listed in Table~\ref{tab: D4}.\medskip

\noindent{\bf Case 1: $R_*H=-H$.} \emph{(There are 10 actions in total.)} 

It follows from \eqref{eq: C1} that $R_*E_i\in \{-E_1,\, -E_2,\, -E_3,\, -E_4\}$ for every $1\le i\le 4$. The rest of the proof is analogous to that of Proposition~\ref{thm: R_obstr}, namely a combinatorial analysis based on \eqref{eq: C2}.
\medskip

\noindent{\bf Case 2: $R_*H=-2H+\sum_{j=1}^3E_{i_j}$.} \emph{(Each of the four possible triples $(i_1,i_2,i_3)$ yields 4 actions, giving 16 actions in total.)} 

Assume that $R_*H=-2H+\sum_{j=1}^3E_j$, where we relabel the classes $E_{i_j}$ without loss of generality.
Let $1\le \ell\le 3$.
We claim that $R_*E_\ell=-S_{ij}$ for $i\ne j\in \{1,2,3\}$.
Applying \eqref{eq: C1} to $R_*H$ and $R_*E_\ell$ forces either $R_*E_\ell = -E_4$ or $-S_{ij}$ for $i\ne j\in \{1,2,3\}$.
Arguing by contradiction, assume that $R_*E_\ell = -E_4$.
Then \eqref{eq: C2} gives $R_*E_4 = -E_\ell$, and applying \eqref{eq: C1} to $R_*H$ and $R_*E_4$, we obtain
$$
0=H\bullet E_4=R_*H\bullet R_*E_4=\Big(-2H+\sum_{j=1}^3E_j\Big)\bullet (-E_\ell)=1,
$$
which is a contradiction.
For $R_*E_4$, we have either $R_*E_4=-E_4$ or $-S_{ij}$ for $i\ne j\in\{1,2,3\}$.
Since there are only three possible choices $-S_{ij}$ for $R_*E_\ell$ with $1\le \ell\le 3$, the latter case, namely $R_*E_4=-S_{ij}$, cannot occur.
Otherwise, two columns in $R_*$ are linearly dependent.
This implies that $R_*E_4 = -E_4$.
The discussion so far yields that the $4\times 4$ minor matrix of $R_*$ by removing the last row and column is the same situation as in the computing of the homological actions in the case $\D_3$ with $R_*H=-2H-\sum_{i=1}^3E_i$, see Table~\ref{tab: main_result}.
Therefore, we have the four possible homological actions for $R_*$.\medskip

\noindent 
By adapting the argument in the proof of Proposition~\ref{prop: correspondence}, we obtain the correspondence between the homological actions $R_*$ and the corresponding surfaces in  Table~\ref{tab: D4}.
Here, the connectedness of real Lagrangians in $\D_4$ follows by the same argument as in Section~\ref{sec: connectedness}, and their diffeomorphism types are determined directly by Smith theory.
\end{proof}

On the other hand, $\D_5$ contains a disconnected Lagrangian surface. More precisely, we now discuss an anti-symplectic involution of $\D_5$ fixing a copy of $S^2\sqcup S^2$. To that end, recall that $\D_5$ can be identified with a smooth complete intersection of two quadrics in $\C P^4$.
See \cite[Corollary~A4.2.4]{DeItKh00} and \cite[pg.118]{Kr18}. We prove this for the reader's convenience. 

Consider the smooth complete intersection of two quadrics in $(\C P^4,\ow_{\FS})$
$$
X=\{\boldsymbol{z}= [z_0:z_1:z_2:z_3:z_4]\in \C P^4\mid P(\boldsymbol{z})=0,\ Q(\boldsymbol{z})=0\},
$$
where
$$
P(\boldsymbol{z})=z_0^2+2z_1^2+3z_2^2-z_3^2-z_4^2\quad\text{and}\quad Q(\boldsymbol{z})=z_0^2+3z_1^2+5z_2^2-2z_3^2+2z_4^2
$$
are quadratic polynomials.

\begin{proposition}\label{prop: d5_realLag}
Let $(X,\omega_X)$ be the above complete intersection equipped with the restriction $\ow_X:=\ow_{\FS}|_X$ of the Fubini-Study symplectic form. Then
    \begin{enumerate}
        \item $(X,\omega_X)$ is symplectomorphic to $\D_5$;
        \item complex conjugation on $\CP^4$ restricts to an anti-symplectic involution $R$ on $X$ which fixes a copy of $S^2\sqcup S^2$. 
    \end{enumerate}
\end{proposition}

\begin{proof}
We start by proving the first point. Let $h\in H^2(\C P^4)$ be the hyperplane class.
Suppose that $\ow_{\FS}$ is normalized so that $[\ow_{\FS}]=h$.
Since both defining polynomials $P$ and $Q$ have degree 2, the adjunction formula gives
$$
K_X=(K_{\C P^4}+2h+2h)|_X=(-5h+4h)|_X=-h|_X,
$$
where $K_X$ and $K_{\C P^4}$ denote the canonical classes of $X$ and $\C P^4$, respectively.
Hence, $c_1(X)=-K_X=h|_X=[\ow_X]$, so that $(X,\ow_X)$ is monotone.
Since $X$ is a del Pezzo surface of degree 4, it is diffeomorphic to $\D_5=\C P^2\#5\overline{\C P}^2$; see, for example, \cite[p.~550]{GrHa78}.
Let $\phi\colon \D_5 \longhookrightarrow  X\subset \C P^4$ be the anticanonical embedding.
Since $\phi^*(h|_X)=-K_{\D_5}$ and $h|_X=[\ow_X]$, we obtain $\phi^*[\ow_X]=[\ow_{\D_5}]\in H^2(\D_5;\R)$.
We refer to \cite[p.~550--552]{GrHa78} for details on the anticanonical embedding.
The classification of symplectic del Pezzo surfaces now implies that $(X,\ow_X)$ is symplectomorphic to $(\D_5,\ow_{\D_5})$, proving the first point. 

To prove the second point, note that since $P$ and $Q$ have real coefficients, complex conjugation $C$ on $\C P^4$ induces an involution $R:=C|_X$ on $X$.
This involution $R$ is anti-symplectic with respect to the restricted Fubini--Study form $\ow_X$, and its fixed locus is diffeomorphic to $S^2\sqcup S^2$.
Notice that $\Fix(R)=X\cap \R P^4$ is a real locus of~$X$.
We shall show that
$$
\Fix(R)=\{\boldsymbol{x}=[x_0:x_1:x_2:x_3:x_4]\in \R P^4\mid P(\boldsymbol{x})=0=Q(\boldsymbol{x}) \}
$$
is diffeomorphic to $S^2\sqcup S^2$.
First, suppose that $x_4=0$.
The equations $2P-Q=0$ and $Q-P=0$ then give $x_0^2+x_1^2+x_2^2=0$ and  $x_1^2+2x_2^2-x_3^2=0$
so that $x_0=x_1=x_2=x_3=0$.
Hence, $\Fix(R)\cap \{x_4=0\}=\varnothing$.
Now suppose that $x_4\ne 0$.
In the affine chart $x_4=1$, subtracting the two defining equations yields $x_1^2+2x_2^2+3=x_3^2$.
This gives $\pm x_3=\sqrt{3+x_1^2+2x_2^2}\ge\sqrt{3}$.
Also, the equation $2P-Q=0$ reads $x_0^2+x_1^2+x_2^2=4$.
Combining the two equations, the fixed locus $\Fix(R)$ is diffeomorphic to a disjoint union of two spheres.
\end{proof}

In a similar fashion, one can construct a disconnected real Lagrangian in $\D_6$ diffeomorphic to $S^2\sqcup \R P^2$, see \cite[Corollary A4.1]{DeItKh00}.

{\small
\bibliographystyle{alpha}
\bibliography{mybibfile}
}
\vspace{0.5cm}
\noindent
\footnotesize
{J. Brendel, D-Math, ETH Z\"{u}rich, R\"{a}mistrasse 101, 8092 Z\"{u}rich, Switzerland\vspace{0.1cm}\\
\emph{E-mail address: }\texttt{joe.brendel@math.ethz.ch}\vspace{0.4cm}\\
{J. Kim, Department of Mathematics and Center for Nano Materials, Sogang University, 35 Baekbeom-ro, Mapo-gu, 04107 Seoul, Republic of Korea\vspace{0.1cm}\\
\emph{E-mail address: }\texttt{joontae@sogang.ac.kr}\vspace{0.4cm}\\
J. Moon, Department of Mathematics and Center for Nano Materials, Sogang University, 35 Baekbeom-ro, Mapo-gu, 04107 Seoul, Republic of Korea\vspace{0.1cm}\\
\emph{E-mail address: }\texttt{jiyeonm@sogang.ac.kr}
}

\end{document}